\documentclass[10pt,reqno]{amsart}

\usepackage{enumerate}
\usepackage{amsmath, amssymb, amsthm,amsfonts}
\usepackage{mathrsfs}
\usepackage{esint}
\usepackage{xcolor}
\usepackage{mathtools}
\usepackage{hyperref}
\usepackage{bm}
\usepackage{accents}
\usepackage[foot]{amsaddr}
\usepackage{todonotes}

\makeatletter

\numberwithin{equation}{section}

\newtheorem{thm}{Theorem}[section]
\newtheorem{theorem}[thm]{Theorem}
\newtheorem{lemma}[thm]{Lemma}

\newtheorem{proposition}[thm]{Proposition}
\theoremstyle{definition}

\newtheorem{definition}[thm]{Definition}
\newtheorem{example}[thm]{Example}
\newtheorem{assumption}[thm]{Assumption}
\theoremstyle{remark}

\newtheorem{remark}[thm]{\bf{Remark}}

\newcommand\aint{-\hspace{-0.38cm}\int}

\newcommand\bM{\mathbb{M}}
\newcommand\bN{\mathbb{N}}

\newcommand\bR{\mathbb{R}}

\newcommand\bZ{\mathbb{Z}}

\newcommand\cA{\mathcal{A}}

\newcommand\cL{\mathcal{L}}
\newcommand\cM{\mathcal{M}}

\newcommand\cR{\mathcal{R}}

\begin{document}

\title[Weighted $L_p$-theory for degenerate and singular elliptic equations]{Weighted $L_p$-theory for degenerate and singular elliptic equations with variably partially BMO coefficients}

\author{Ildoo Kim}
\address{Department of Mathematics, Korea University, 145 Anam-ro, Seongbuk-gu, Seoul 02841, Republic of Korea}
\email{waldoo@korea.ac.kr}
\thanks{I. Kim was supported by the National Research Foundation of Korea (NRF) grants funded by the Korea government (MSIT) (RS-2025-16065358 and RS-2026-25518141).}

\author{Junhee Ryu}
\address{School of Mathematics, Korea Institute for Advanced Study, 85 Hoegi-ro, Dongdaemun-gu, Seoul, 02455, Republic of Korea}
\email{junhryu@kias.re.kr}
\thanks{J. Ryu was supported by a KIAS Individual Grant (MG101501) at Korea Institute for Advanced Study and by the National Research Foundation of Korea (NRF) grant funded by the Korea government (MSIT) (No. RS-2026-25477288).}



\begin{abstract}
We study second-order elliptic equations in non-divergence and divergence forms on $\bR^d$ whose leading and lower-order coefficients share a common factor $\psi>0$. 
We establish unique solvability and estimates in $\psi$-weighted Sobolev spaces with Muckenhoupt $A_p$ weights, provided that $\ln{\psi}$ has bounded derivatives.
Admissible $\psi$ include polynomially or exponentially growing or decaying functions, so the equations can be degenerate or singular at infinity.
The leading coefficients are allowed to be merely measurable in one direction, which may differ at different points in the domain, and to have small mean oscillation in the remaining variables. As an application, we obtain corresponding results on the half-space for equations degenerating quadratically only in the normal direction, with arbitrary power weights and no boundary condition.
\end{abstract}

\maketitle

\section{Introduction}

In this paper, we establish weighted $L_p$-estimates and unique solvability for two classes of second-order elliptic equations in non-divergence and divergence forms whose coefficients are degenerate or singular. First, we consider equations on $\bR^d$ whose leading coefficients are of the form $\psi a^{ij}$, where $\psi>0$ may tend to zero or infinity as $|x|\to\infty$, so that the equations can be degenerate or singular at infinity.
 We also allow the lower-order coefficients to behave like $\psi$: they are merely measurable and bounded by a constant multiple of $\psi$, without any regularity or sign condition.
In particular, the lower-order coefficients may also be degenerate or singular.

Second, we consider equations on the half-space $\bR_+^d$ that degenerate quadratically in the normal direction and are nondegenerate in the tangential directions.
By using the logarithmic change of variables in the normal direction, we reduce these equations to equations of the first class.

\subsection{Degenerate and singular elliptic equations on the whole space}

Let $d\geq1$, $p\in(1,\infty)$, and $\lambda>0$. The first part of this paper is devoted to the study of the non-divergence form equation
\begin{equation} \label{eq11300042}
\psi a^{ij}u_{x^ix^j}+\psi b^iu_{x^i}+\psi(c-\lambda)u=f
\end{equation}
and the divergence form equation
\begin{equation} \label{eq11300041}
D_{x^i}\left(\psi a^{ij}u_{x^j}+\psi\hat{b}^iu\right)+\psi b^iu_{x^i}+\psi(c-\lambda)u=D_{x^i}f_i+f_0
\end{equation}
on $\bR^d$.
Here, we use Einstein's summation convention throughout the paper.
The leading coefficients $a^{ij}$ are bounded and uniformly elliptic. Moreover, they are allowed to be merely measurable in one direction and are required to have small mean oscillation in the remaining variables.
 Specifically, the direction in which the coefficients are merely measurable may differ at different points in the domain.
The lower-order coefficients, $b^i$, $\hat{b}^i$, and $c$ are bounded measurable functions.
No additional regularity or sign conditions are imposed on $b^i$, $\hat{b}^i$, and $c$.

We first introduce the conditions imposed on $\psi$. For \eqref{eq11300042}, we assume that $\psi\in C_{\text{loc}}^{1,1}(\bR^d)$, $\psi>0$, and
\begin{equation} \label{eq11301432}
\mathop{\mathrm{ess\,sup}}_{x\in\bR^d}\left(\frac{|\nabla\psi(x)|}{\psi(x)}+\frac{|\nabla^2\psi(x)|}{\psi(x)}\right)\leq K_\psi<\infty.
\end{equation}
For \eqref{eq11300041}, we assume only that $\psi\in C_{\text{loc}}^{0,1}(\bR^d)$, $\psi>0$, and
\begin{equation} \label{eq11301433}
\mathop{\mathrm{ess\,sup}}_{x\in\bR^d}\frac{|\nabla\psi(x)|}{\psi(x)}\leq K_\psi<\infty.
\end{equation}
In both cases, $\ln\psi$ is globally Lipschitz continuous, and
\begin{equation*}
e^{-K_\psi|x-y|}\psi(y)\leq\psi(x)\leq e^{K_\psi|x-y|}\psi(y),\quad x,y\in\bR^d.
\end{equation*}
Thus, $\psi$ is comparable to a constant on each unit ball, with a comparison constant independent of the center, and its growth and decay at infinity are at most exponential. See Proposition \ref{prop11211054}.
For example, the functions
\begin{equation*}
\psi(x)=(1+|x|^2)^{k/2},\quad k\in\bR,
\end{equation*}
and
\begin{equation*}
\psi(x)=e^{c\cdot x},\quad c\in\bR^d,
\end{equation*}
satisfy both \eqref{eq11301432} and \eqref{eq11301433}. The first function allows polynomial growth or decay of arbitrary order. When $c\neq0$, the second function grows exponentially in the direction of $c$ and decays exponentially in the opposite direction. Therefore, the leading coefficients in \eqref{eq11300042} and \eqref{eq11300041} may be degenerate or singular at infinity. The lower-order coefficients $\psi b^i$, $\psi\hat{b}^i$, and $\psi c$ may also be degenerate or singular. 
Further examples of admissible $\psi$ are presented in Section \ref{sec_counter}, where we also show that the main results may fail without the derivative bounds on $\psi$.

We now describe our first main result.
Let $w\in A_p(\bR^d)$, where $A_p(\bR^d)$ denotes the Muckenhoupt class of weights.
 
Then there exists $\lambda_0\geq1$ such that for every $\lambda>\lambda_0$, equation \eqref{eq11300042} has a unique strong solution in $W_{p,\psi}^2(\bR^d,w)$ for any $f\in L_p(\bR^d,w)$, and equation \eqref{eq11300041} has a unique weak solution in $W_{p,\psi}^1(\bR^d,w)$ for any $f_i\in L_p(\bR^d,w)$, $i=0,\ldots,d$. More precisely, we obtain
\begin{equation*}
    \|\psi D^2u\|_{L_p(\bR^d,w)}+\sqrt{\lambda}\|\psi\nabla u\|_{L_p(\bR^d,w)}+\lambda\|\psi u\|_{L_p(\bR^d,w)}\leq C\|f\|_{L_p(\bR^d,w)}
\end{equation*}
and
\begin{equation*}
    \|\psi\nabla u\|_{L_p(\bR^d,w)}+\sqrt{\lambda}\|\psi u\|_{L_p(\bR^d,w)}\leq C\left(\sum_{i=1}^d\|f_i\|_{L_p(\bR^d,w)}+\lambda^{-1/2}\|f_0\|_{L_p(\bR^d,w)}\right),
\end{equation*}
respectively.
 Here, the constant $C$ is independent of $\lambda$.
In the estimates above, $\psi$ appears only in the norms of the solution and its derivatives.
In particular, we obtain solutions for forcing terms in the standard space $L_p(\bR^d,w)$, even when the coefficients are degenerate or singular at infinity.
Furthermore, we establish our results in weighted Sobolev spaces involving Muckenhoupt weights. These weights are introduced independently of the degeneracy or singularity of the coefficients. 

We next review related literature. Elliptic equations with unbounded coefficients on $\bR^d$ arise, for example, as Kolmogorov equations of diffusion processes. 
For equations with bounded leading coefficients but unbounded lower-order coefficients, we refer the reader to \cite{DL95} for Ornstein-Uhlenbeck operators, to \cite{CV87,MPSR05} for equations with a zeroth-order coefficient larger than the squared drift, and to \cite{K09growing,KP10} for Schauder and Sobolev estimates without such a relation between the coefficients.
Operators with unbounded diffusion coefficients were studied in \cite{FL07,MPP05,MPR10,MS12}. In particular, the authors in \cite{MS12} considered $(1+|x|^\alpha)\Delta$ with $\alpha>2$ and $d\geq3$. They proved analytic semigroup generation in $L_p(\bR^d)$ for $d/(d-2)<p<\infty$ and characterized the domain when $\alpha<d/p'$, where $p'=p/(p-1)$. See also \cite{MST14} for operators with drift terms and more general leading coefficients, and \cite{BGRT18,CRT16,LR15} for operators with potential terms.

Let us also discuss elliptic equations whose coefficients degenerate or blow up at finite points. A typical class consists of equations whose ellipticity bounds are given in terms of Muckenhoupt weights. Such equations were studied in \cite{FKS82}, where the local boundedness, the Harnack inequality, and the H\"older continuity of weak solutions were proved for $A_2$ weights.
For Calder\'on-Zygmund type gradient estimates, we refer the reader to \cite{BDGP22,CMP18}.
While the measure associated with the weight in these works has the doubling property, in the present paper, $\psi$ is locally bounded away from zero and infinity, and no doubling condition is imposed on the measure $\psi^p dx$.
Another typical example is the operator $|x|^\alpha\Delta$, which degenerates or becomes singular at the origin. See \cite{MOSS16,MS14} for the associated semigroup results, and \cite{MSS15,MSS16} for related weighted Calder\'on-Zygmund and Rellich inequalities.
We remark that for $\alpha\neq0$, the factor $\psi(x)=|x|^\alpha$ does not satisfy our assumptions, since $|\nabla\psi|/\psi$ is unbounded near the origin.

Finally, for uniformly elliptic equations with discontinuous leading coefficients, we refer the reader to \cite{CFL93,Krylec} for VMO coefficients, to \cite{KK07} for coefficients measurable in one variable, and to \cite{D11,K09} for variably partially VMO coefficients. Divergence form equations and systems were treated in \cite{DK10,DK11high,DK11BMO}, and $A_p$-weighted and mixed-norm estimates were established in \cite{DK18}.
The weighted estimates used in this paper are stated in Proposition \ref{prop11262233}. To the best of our knowledge, $A_p$-weighted estimates for non-divergence form equations are not available in the literature when the direction in which the coefficients are merely measurable may differ at different points in the domain. For this reason, we give their proofs in Appendix \ref{sec_class}, where we also include proofs of the corresponding estimates for divergence form equations.

\subsection{Anisotropically degenerate elliptic equations on the half-space}

Let $d\geq1$, $p\in(1,\infty)$, $\theta\in\bR$, and $\lambda>0$. The second part of this paper is devoted to the study of the non-divergence form equation
\begin{align} \label{eq12010005}
(x^1)^2\bar{a}^{11}u_{x^1x^1}+2x^1\sum_{j=2}^d\bar{a}^{1j}u_{x^1x^j}+\sum_{i,j=2}^d\bar{a}^{ij}u_{x^ix^j} +x^1\bar{b}^1u_{x^1}+\sum_{i=2}^d\bar{b}^iu_{x^i}+(\bar{c}-\lambda)u=g 
\end{align}
and the divergence form equation
\begin{align} \label{eq12010006}
&D_{x^1}\left((x^1)^2\bar{a}^{11}u_{x^1}+x^1\sum_{j=2}^d\bar{a}^{1j}u_{x^j}+x^1\hat{b}^1u\right)+\sum_{i=2}^dD_{x^i}\left(x^1\bar{a}^{i1}u_{x^1}+\sum_{j=2}^d\bar{a}^{ij}u_{x^j}+\hat{b}^iu\right) \nonumber
\\
&\quad+x^1\bar{b}^1u_{x^1}+\sum_{i=2}^d\bar{b}^iu_{x^i}+(\bar{c}-\lambda)u =D_{x^1}(x^1g_1)+\sum_{i=2}^dD_{x^i}g_i+g_0 
\end{align}
on the half-space $\bR_+^d=\{x=(x^1,x')\in\bR^d:x^1>0\}$.
The leading coefficients $\bar{a}^{ij}$ are bounded and uniformly elliptic, and the lower-order coefficients $\bar{b}^i$, $\hat{b}^i$, and $\bar{c}$ are bounded measurable functions, and no additional regularity or sign conditions are imposed on them.
In these equations, a factor of $x^1$ is assigned to each derivative in the $x^1$-direction, while no additional factor is introduced for derivatives in the remaining variables.
Thus, the equations degenerate quadratically in the normal direction and remain nondegenerate in the tangential directions.
In the particular case when $d=1$, \eqref{eq12010005} becomes a well-known ordinary differential equation, namely the Euler-type equation with variable coefficients.

We now describe the second main result in this paper.
We consider Sobolev spaces with respect to the power measure $(x^1)^{\theta-1}dx$. More precisely, $H_{p,\theta}^k(\bR_+^d)$, $k=1,2$, denotes the Sobolev space with respect to this measure in which a factor of $x^1$ is assigned to each differentiation in $x^1$.
Suppose that the leading coefficients satisfy the same oscillation condition as in the preceding subsection in the logarithmic coordinates $y=(\ln x^1,x')$. In other words, the condition is imposed on $\bar{a}^{ij}(e^{y^1},y')$.
Then there exists $\lambda_0\geq1$ such that for every $\lambda>\lambda_0$, equation \eqref{eq12010005} has a unique strong solution in $H_{p,\theta}^2(\bR_+^d)$, and equation \eqref{eq12010006} has a unique weak solution in $H_{p,\theta}^1(\bR_+^d)$, together with the corresponding estimates. See Theorem \ref{thm_main_half} for the precise statements.
The constants in the estimates are independent of $\lambda$, but they and $\lambda_0$ may depend on $\theta$.
As in the preceding subsection, we also allow additional Muckenhoupt weights, which are of the form $w_1(\ln x^1)w_2(x')$ with $w_1\in A_p(\bR)$ and $w_2\in A_p(\bR^{d-1})$.

In these results, the power $\theta\in\bR$ is arbitrary, and no boundary condition is imposed on $\{x^1=0\}$.
Indeed, under the logarithmic change of variables $y^1=\ln x^1$ and $y'=x'$, the half-space $\bR_+^d$ is mapped onto $\bR^d$, the boundary corresponds to $y^1\to-\infty$, and
\begin{equation*}
(x^1)^{\theta-1}dx=e^{\theta y^1}dy=\psi(y)^pdy,\quad \psi(y):=e^{\frac{\theta}{p}y^1}.
\end{equation*}
Thus, \eqref{eq12010005} and \eqref{eq12010006} are reduced to equations of the forms \eqref{eq11300042} and \eqref{eq11300041} with this exponential function $\psi$, and the weighted Sobolev spaces determine the admissible behavior of solutions near the boundary.
We note that $\psi^p\notin A_p(\bR^d)$ unless $\theta=0$, which is one of the reasons why exponential functions are introduced in the preceding subsection.

We next review related results on the half-space.
In \cite{DK15,KK04,Khalf}, weighted Sobolev spaces with power weights were introduced to study nondegenerate elliptic and parabolic equations.
Equations whose coefficients degenerate or become singular like a power of the distance to the boundary were considered in \cite{DP21,DPT23,DPT24,L00,MNS23,MNS24}.
In particular, the authors in \cite{MNS23} studied operators of the form
\begin{equation*}
y^{\alpha_1}\Delta_x+y^{\alpha_2}\left(D_{yy}+cy^{-1}D_y-by^{-2}\right)
\end{equation*}
on $\{y>0\}$, where $b$ and $c$ are constants, $\alpha_2<2$, and $\alpha_2-\alpha_1<2$.
The model operator $(x^1)^2D_{x^1x^1}+\Delta_{x'}$ associated with \eqref{eq12010005} corresponds to the case $(\alpha_1,\alpha_2)=(0,2)$.
Equations with second-order coefficients of the form $(x^1)^2a^{ij}$ were studied in \cite{DR25deg,DR24}. We consider a different class of equations in which degeneracy is confined to the normal direction.

The paper is organized as follows. In Section \ref{sec_main}, we introduce the function spaces, assumptions, and main results. In Section \ref{sec_counter}, we present examples of admissible $\psi$ and the Gaussian counterexample. In Section \ref{sec_func}, we establish properties of the weighted Sobolev spaces. Section \ref{sec_proof} is devoted to the proofs of the main theorems. Finally, in Appendix \ref{sec_class}, we prove the weighted estimates for uniformly elliptic equations with variably partially BMO coefficients.

\section{Settings and Main Results} \label{sec_main}

We first introduce notation used throughout the paper.
 As usual, $\bR^d$ stands for the Euclidean space of points.
We also write $\bR_{+}^{d}=\{x\in\bR^{d}:x^{1}>0\}$.
For $x_0\in\bR^d$ and $r>0$, let $B_r(x_0):=\{x\in\bR^d: |x-x_0|<r\}$ and $B_r:=B_r(0)$.
When $d\geq2$, we write $x=(x^1,x')\in\bR\times\bR^{d-1}$ with $x'=(x^2,\dots,x^d)$, and define $B_r'(y_0'):=\{y'\in\bR^{d-1}:|y'-y_0'|<r\}$ for $y_0'\in\bR^{d-1}$.
For a measurable set $E\subset\bR^d$ with $0<|E|<\infty$, and $g\in L_{1,\text{loc}}(\bR^d)$, we write
\begin{equation*}
    (g)_E=\aint_E g(x)dx:=\frac{1}{|E|}\int_E g(x) dx.
\end{equation*}
We denote by $C_{c}^{\infty}(\bR^{d})$ the space of smooth functions on $\bR^{d}$ with compact support.
Partial derivatives are denoted by $u_{x^i}=D_{x^i}u=\partial_{x^i}u$, $u_{x^i x^j}=D_{x^i x^j}u=\partial_{x^i}\partial_{x^j}u$, $\nabla u=(u_{x^1},\dots,u_{x^d})$, and $D^2 u=\nabla^2 u=(u_{x^i x^j})_{i,j=1}^d$.
For any vector or matrix $A$, $|A|$ denotes its Euclidean norm.
For $\alpha\in(0,1]$ and $D\subset \bR^d$,
\begin{equation*}
    [g]_{C^{0,\alpha}(D)}:=\sup_{ \substack{x,y\in D, \\ x\neq y}} \frac{|g(x)-g(y)|}{|x-y|^\alpha}.
\end{equation*}

For $k\geq 1$ and $1<p<\infty$, a locally integrable function $w:\bR^k\to(0,\infty)$ belongs to the Muckenhoupt class $A_p(\bR^k)$ \cite{G14, M72} if

\begin{equation*}
[w]_{A_p(\bR^k)}:=\sup_{B\subset\bR^k}\left(\aint_B w(z)dz\right)\left(\aint_B w(z)^{-\frac{1}{p-1}}dz\right)^{p-1}<\infty,
\end{equation*}
where the supremum is taken over all balls $B\subset\bR^k$.

\subsection{Main results on the whole space}

\begin{definition} \label{def_space}
Let $1<p<\infty$, $w\in A_p(\bR^d)$, and $\psi\in C_{\text{loc}}^{0,1}(\bR^d)$ be a positive function. When second-order derivatives are considered, we additionally assume that $\psi\in C_{\text{loc}}^{1,1}(\bR^d)$.

\begin{enumerate}[$(i)$]

\item $L_p(\bR^d,w)$ is the space of measurable functions $f:\bR^d\to\bR$ with finite norm
\begin{equation*}
    \|f\|_{L_p(\bR^d,w)}:=\left(\int_{\bR^d}|f(x)|^p w(x)dx\right)^{1/p}.
\end{equation*}
When $w\equiv 1$, we write $L_p(\bR^d)=L_p(\bR^d,1)$.

\item For $k\in\{1,2\}$, we denote by $W_p^k(\bR^d,w)$ the Sobolev space of functions $v\in W_{1,\text{loc}}^k(\bR^d)$ with finite norm
\begin{align*}
\|v\|_{W_p^1(\bR^d,w)} &:= \|v\|_{L_p(\bR^d,w)}+\|\nabla v\|_{L_p(\bR^d,w)},
\\
\|v\|_{W_p^2(\bR^d,w)} &:= \|v\|_{L_p(\bR^d,w)}+\|\nabla v\|_{L_p(\bR^d,w)}+\|D^2v\|_{L_p(\bR^d,w)}.
\end{align*}
When $w\equiv1$, we write $W_p^k(\bR^d):=W_p^k(\bR^d,1)$.

\item For $k\in\{1,2\}$, we denote by $W_{p,\psi}^k(\bR^d,w)$ the space of functions $u\in W_{1,\text{loc}}^k(\bR^d)$ with finite norm
\begin{align*}
\|u\|_{W_{p,\psi}^1(\bR^d,w)}&:=\|\psi u\|_{L_p(\bR^d,w)}+\|\psi\nabla u\|_{L_p(\bR^d,w)},
\\
\|u\|_{W_{p,\psi}^2(\bR^d,w)}&:=\|\psi u\|_{L_p(\bR^d,w)}+\|\psi\nabla u\|_{L_p(\bR^d,w)}+\|\psi D^2u\|_{L_p(\bR^d,w)}.
\end{align*}
When $w\equiv1$, we write $W_{p,\psi}^k(\bR^d):=W_{p,\psi}^k(\bR^d,1)$.
\end{enumerate}
\end{definition}

Let $a^{ij}(x)$, $b^i(x)$, $\hat{b}^i(x)$, and $c(x)$ ($i,j=1,\dots,d$) be real-valued bounded measurable functions on $\bR^d$. For non-divergence form equations, we assume without loss of generality that $a^{ij}=a^{ji}$; for divergence form equations, symmetry of $a^{ij}$ is not required. Let $M_0>0$ be a constant such that
\begin{equation} \label{eqbound}
\mathop{\text{ess\,sup}}_{x\in\bR^d} \left(\sum_{i=1}^d\left(|b^i(x)|+|\hat{b}^i(x)|\right)+|c(x)|\right) \leq M_0.
\end{equation}

We now introduce the equations under consideration.
For $\lambda\in(0,\infty)$, we consider on $\bR^d$ both the non-divergence form equation
\begin{equation} \label{eq_nondiv}
    \begin{aligned}
        \cL_\psi u-\lambda\psi u&:=\psi a^{ij}u_{x^i x^j}+\psi b^iu_{x^i}+\psi(c-\lambda)u=f
    \end{aligned}
\end{equation}
and the divergence form equation
\begin{equation} \label{eq_div}
    \begin{aligned}
        \cL_\psi^{\text{div}}u-\lambda\psi u&:=D_{x^i}\!\left(\psi a^{ij}u_{x^j}+\psi\hat{b}^iu\right) \\
        &\quad+\psi b^iu_{x^i}+\psi(c-\lambda)u=D_{x^i}f_i+f_0.
    \end{aligned}
\end{equation}

A function $u\in W_{p,\psi}^2(\bR^d,w)$ is called a strong solution to \eqref{eq_nondiv} if it satisfies \eqref{eq_nondiv} a.e. in $\bR^d$. 
In the divergence form case, a function $u\in W_{p,\psi}^1(\bR^d,w)$ is called a weak solution to \eqref{eq_div} if for every test function $\varphi\in C_c^\infty(\bR^d)$,
\begin{equation} \label{eq_weak}
    \begin{aligned}
        &\int_{\bR^d}\psi\left(a^{ij}u_{x^j}+\hat{b}^iu\right)\varphi_{x^i}dx-\int_{\bR^d}\psi\left(b^iu_{x^i}+(c-\lambda)u\right)\varphi dx
        \\
        &= \int_{\bR^d}f_i\varphi_{x^i}dx-\int_{\bR^d}f_0\varphi dx.
    \end{aligned}
\end{equation}

We next impose the standard ellipticity condition on the leading coefficients.

\begin{assumption} \label{as_ellip}
There exist constants $0<\nu_1\leq\nu_2<\infty$ such that for a.e. $x\in\bR^d$ and all $\xi=(\xi_1,\dots,\xi_d)\in\bR^d$,
\begin{equation} \label{eq_ellip}
    \nu_1|\xi|^2\leq a^{ij}(x)\xi_i\xi_j, \qquad |A(x)\xi|\leq\nu_2|\xi|,
\end{equation}
where $A(x):=\left(a^{ij}(x)\right)_{i,j=1}^d$.
\end{assumption}

The following condition on partial mean oscillation is imposed only when $d\geq2$. For $d\geq2$, $x_0\in\bR^d$, $r>0$, and $\cR\in O(d)$, where $O(d)$ denotes the group of orthogonal $d\times d$ matrices, write $y=\cR(x-x_0)=(y^1,y')\in\bR\times\bR^{d-1}$, define the rotated cylinder $C_r(x_0)=C_{r,\cR}(x_0):=\{x\in\bR^d:|y^1|<r,\,|y'|<r\}$, and define the partial average over the $(d-1)$-dimensional slice $B_r'=\{y'\in\bR^{d-1}:|y'|<r\}$ by
\begin{equation*}
    \bar{A}_{x_0,r}(y^1):=\aint_{|y'|<r}A(x_0+\cR^{-1}(y^1,y'))dy'.
\end{equation*}

\begin{assumption}[$\delta$] \label{as_smo}
There exists $R_0>0$ such that for every $x_0\in\bR^d$ and $r\in(0,R_0]$, one can find an orthogonal matrix $\cR=\cR(x_0,r)\in O(d)$ satisfying
\begin{equation} \label{eq_smo}
    \aint_{C_r(x_0)}|A(x)-\bar{A}_{x_0,r}(y^1)|dx\leq\delta, \qquad y=(y^1,y')=\cR(x-x_0).
\end{equation}
\end{assumption}

\begin{remark}
Under Assumption \ref{as_smo}, the coefficients are allowed to be merely measurable in one direction, while their mean oscillation in the remaining variables is small. This direction can be chosen separately for each ball $B_r(x_0)$ through a rotation of coordinates and may vary with $x_0$ and $r$.

In the particular case when $\cR\equiv I_d$, the coefficients may be merely measurable in $x^1$, and the assumption reduces to the fixed-direction partially SMO (small mean oscillation) condition (see, e.g., \cite[Assumption 6.2]{DK18}). For example, any matrix of the form $A(x)=A_0(x^1)$ satisfying the ellipticity and boundedness assumptions satisfies \eqref{eq_smo} with zero mean oscillation.

Finally, when $d=1$, Assumption \ref{as_smo} is satisfied whenever the coefficient $a^{11}$ is measurable and satisfies $\nu_1\leq a^{11}\leq\nu_2$.
\end{remark}

\begin{assumption} \label{as_psi}
Let $K_\psi\geq 0$ be a constant.

\begin{enumerate}[$(i)$]
\item \emph{(First-order condition for divergence form)} $\psi\in C_{\text{loc}}^{0,1}(\bR^d)$, $\psi(x)>0$ on $\bR^d$, and
\begin{equation} \label{eq11181438}
    \mathop{\text{ess\,sup}}_{x\in\bR^d}\frac{|\nabla\psi(x)|}{\psi(x)}\leq K_\psi<\infty.
\end{equation}

\item \emph{(Second-order condition for non-divergence form)} $\psi\in C_{\text{loc}}^{1,1}(\bR^d)$, $\psi(x)>0$ on $\bR^d$, and
\begin{equation} \label{eq11181439}
    \mathop{\text{ess\,sup}}_{x\in\bR^d}\left(\frac{|\nabla\psi(x)|}{\psi(x)}+\frac{|\nabla^2\psi(x)|}{\psi(x)}\right)\leq K_\psi<\infty.
\end{equation}
\end{enumerate}
\end{assumption}

The following theorem treats both the non-divergence form equation \eqref{eq_nondiv} and the divergence form equation \eqref{eq_div}.

\begin{theorem} \label{thm_main_whole}
Let $p\in(1,\infty)$, $K_w\geq 1$, and $w\in A_p(\bR^d)$ with $[w]_{A_p(\bR^d)}\leq K_w$. Suppose that Assumption \ref{as_ellip} holds.
Then there exists $\delta=\delta(d,p,\nu_1,\nu_2,K_w)>0$ such that the following assertions hold whenever Assumption \ref{as_smo} ($\delta$) holds for some $R_0>0$.

\begin{enumerate}[(i)]
\item \emph{(Non-divergence form)}
Under Assumption \ref{as_psi} $(ii)$, there exists $\lambda_0\geq1$, depending only on $d,p,\nu_1,\nu_2$, $M_0,K_\psi,K_w$, and $R_0$, such that for any $\lambda>\lambda_0$ and $f\in L_p(\bR^d,w)$, equation \eqref{eq_nondiv} has a unique strong solution $u\in W_{p,\psi}^2(\bR^d,w)$ satisfying
\begin{equation} \label{est_nondiv}
    \|\psi D^2 u\|_{L_p(\bR^d,w)}+\sqrt{\lambda}\|\psi\nabla u\|_{L_p(\bR^d,w)}+\lambda\|\psi u\|_{L_p(\bR^d,w)}\leq C\|f\|_{L_p(\bR^d,w)},
\end{equation}
where $C>0$ depends only on $d,p,\nu_1,\nu_2,K_\psi$, and $K_w$.

\item \emph{(Divergence form)}
Under Assumption \ref{as_psi} $(i)$, there exists $\lambda_0\geq1$, depending only on $d,p,\nu_1,\nu_2$, $M_0,K_\psi,K_w$, and $R_0$, such that for any $\lambda>\lambda_0$ and $f_0,f_1,\dots,f_d\in L_p(\bR^d,w)$, equation \eqref{eq_div} has a unique weak solution $u\in W_{p,\psi}^1(\bR^d,w)$ satisfying
\begin{equation} \label{est_div}
    \|\psi\nabla u\|_{L_p(\bR^d,w)}+\sqrt{\lambda}\|\psi u\|_{L_p(\bR^d,w)}\leq C\left(\sum_{i=1}^d\|f_i\|_{L_p(\bR^d,w)}+\frac{1}{\sqrt{\lambda}}\|f_0\|_{L_p(\bR^d,w)}\right),
\end{equation}
where $C>0$ depends only on $d,p,\nu_1,\nu_2,K_\psi$, and $K_w$.
\end{enumerate}
\end{theorem}

\begin{remark} \label{rem11182348}
We show that our results can be extended to mixed-norm spaces.
Let $\vec{p}=(p_{1},\ldots,p_{d})\in(1,\infty)^{d}$ and $\vec{w}=(w_{1},\ldots,w_{d})$, where $w_{i}\in A_{p_{i}}(\bR)$ and $[w_{i}]_{A_{p_{i}}(\bR)}\leq K_{w}$.
We define the mixed norm by
\begin{align*}
    \|f\|_{L_{\vec{p}}(\bR^{d},\vec{w})} &:= \Biggl(\int_{\bR}\biggl(\int_{\bR}\cdots\left(\int_{\bR}|f(x)|^{p_{d}}w_{d}(x^{d}) dx^{d}\right)^{p_{d-1}/p_{d}}
    \\
    &\qquad\qquad\qquad\qquad\qquad \cdots w_{2}(x^{2}) dx^{2}\biggr)^{p_{1}/p_{2}}w_{1}(x^{1}) dx^{1}\Biggr)^{1/p_{1}}.
\end{align*}
For $k\in\{1,2\}$, the space $W_{\vec{p},\psi}^{k}(\bR^{d},\vec{w})$ consists of all $u\in W_{1,\text{loc}}^{k}(\bR^{d})$ for which
\begin{equation*}
    \|u\|_{W_{\vec{p},\psi}^{k}(\bR^{d},\vec{w})}:=\sum_{j=0}^{k}\|\psi D^{j}u\|_{L_{\vec{p}}(\bR^{d},\vec{w})}<\infty.
\end{equation*}
Here, $D^{0}u:=u$.
Then Theorem \ref{thm_main_whole} holds with $L_{\vec{p}}(\bR^{d},\vec{w})$ and $W_{\vec{p},\psi}^{k}(\bR^{d},\vec{w})$ in place of $L_p(\bR^d,w)$ and $W_{p,\psi}^k(\bR^d,w)$, respectively, where the constants depend on $\vec{p}$ instead of $p$.

We first prove the existence of solutions and the estimates.
Due to the denseness of $C_c^\infty(\bR^d)$ in $L_{\vec{p}}(\bR^{d},\vec{w})$, we may assume that $f\in C_{c}^{\infty}(\bR^{d})$ in the non-divergence case, or $f_{0},\ldots,f_{d}\in C_{c}^{\infty}(\bR^{d})$ in the divergence case.
Let $u$ be the solution given by Theorem \ref{thm_main_whole} with $p=p_d$ and $w\equiv1$.
By Remark \ref{rem11261353}, $u$ coincides with the solution given by the theorem with $p=p_d$ and any $w\in A_{p_d}(\bR^d)$.
Thus, \eqref{est_nondiv} (or \eqref{est_div}) holds for $u$ with $p=p_d$ and any $w\in A_{p_d}(\bR^d)$.
We now apply Rubio de Francia extrapolation repeatedly.
For $\omega\in A_{p_{d}}(\bR^{d-1})$, the product weight $\omega(\tilde{x})w_{d}(x^{d})$ belongs to $A_{p_{d}}(\bR^{d})$, and by Fubini's theorem, each norm in the estimate with this weight takes the form
\begin{equation*}
    \|h\|_{L_{p_{d}}(\bR^{d},\omega w_{d})}=\left\| \|h(\tilde{x},\cdot)\|_{L_{p_{d}}(\bR,w_{d})}\right\|_{L_{p_{d}}(\bR^{d-1},\omega)}.
\end{equation*}
We then apply \cite[Theorem 2.5]{DK18} to the remaining $d-1$ variables with $w_d$ fixed.
By repeating this argument, we obtain the desired estimate in $L_{\vec{p}}(\bR^{d},\vec{w})$.
In particular, $u\in W_{\vec{p},\psi}^{k}(\bR^{d},\vec{w})$, where $k=2$ in the non-divergence case and $k=1$ in the divergence case.
We also note that the $A_p$ constants of the weights used in each step are bounded by a constant depending only on $d$, $\vec{p}$, and $K_{w}$, so that $\delta$ and $\lambda_0$ can be chosen independently of these weights.

Next, we prove the uniqueness of solutions.
We use the fact that $C_c^\infty(\bR^d)$ is dense in $W_{\vec{p},\psi}^{k}(\bR^{d},\vec{w})$ (cf. Proposition \ref{prop11231952}).
In the non-divergence case, let $u\in C_c^\infty(\bR^d)$.
Then $u\in W_{p_d,\psi}^2(\bR^d,w)$ and $\cL_\psi u-\lambda\psi u\in L_{p_d}(\bR^d,w)$ for any $w\in A_{p_d}(\bR^d)$.
Thus, the above extrapolation argument yields
\begin{align*}
    \|\psi D^2u\|_{L_{\vec{p}}(\bR^{d},\vec{w})}+\sqrt{\lambda}\|\psi\nabla u\|_{L_{\vec{p}}(\bR^{d},\vec{w})}+\lambda\|\psi u\|_{L_{\vec{p}}(\bR^{d},\vec{w})} \leq C\|\cL_\psi u-\lambda\psi u\|_{L_{\vec{p}}(\bR^{d},\vec{w})}.
\end{align*}
Due to the denseness, this estimate holds for any $u\in W_{\vec{p},\psi}^{2}(\bR^{d},\vec{w})$, which implies the uniqueness.

In the divergence case, we use a duality argument.
Let $u\in W_{\vec{p},\psi}^{1}(\bR^{d},\vec{w})$ be a weak solution to \eqref{eq_div} with $f_0=f_1=\dots=f_d=0$, and let $v:=\psi u$.
Then, by Lemma \ref{lem11240105} $(ii)$, $v$ is a weak solution to \eqref{eq11240106} with $f_0=f_1=\dots=f_d=0$.
For $g\in C_c^\infty(\bR^d)$, we consider the adjoint equation
\begin{equation*}
    D_{x^j}\left(a^{ij}\phi_{x^i}-\tilde{b}_2^j\phi\right)-\tilde{b}_1^i\phi_{x^i}+(\tilde{c}_{\text{div}}-\lambda)\phi=g \quad\text{in }\bR^d.
\end{equation*}
This equation is of the form \eqref{eq_div} with $\psi\equiv1$, and its leading coefficients $(a^{ji})_{i,j=1}^d$ also satisfy Assumptions \ref{as_ellip} and \ref{as_smo} ($\delta$).
Let $q_i:=p_i/(p_i-1)$ and $w_i^*:=w_i^{-1/(p_i-1)}\in A_{q_i}(\bR)$, and denote $\vec{q}:=(q_1,\ldots,q_d)$ and $\vec{w}^*:=(w_1^*,\ldots,w_d^*)$.
By the existence result proved above with $\vec{q}$ and $\vec{w}^*$ in place of $\vec{p}$ and $\vec{w}$, the adjoint equation has a weak solution $\phi$ such that $\phi,\nabla\phi\in L_{\vec{q}}(\bR^d,\vec{w}^*)$, where we take a smaller $\delta$ and a larger $\lambda_0$ if necessary.
Note that $v,\nabla v\in L_{\vec{p}}(\bR^{d},\vec{w})$ by \eqref{eq11231425}.
Thus, by H\"older's inequality and the denseness of $C_c^\infty(\bR^d)$, we can take $\phi$ as a test function in the equation for $v$, and $v$ as a test function in the equation for $\phi$.
This yields
\begin{equation*}
    \int_{\bR^d}vgdx=0.
\end{equation*}
Since $g\in C_c^\infty(\bR^d)$ is arbitrary, we get $v=0$, and thus $u=0$.
\end{remark}

\begin{remark}
We compare Theorem \ref{thm_main_whole} with a result in \cite{BGRT18}.
Let $\alpha>2$ and $\psi(x):=1+|x|^\alpha$.
For $b_0\in\bR$ and $c_0>0$, let
\begin{equation*}
    \cA_{c_0}:=\psi\Delta+b_0|x|^{\alpha-2}x\cdot\nabla-c_0|x|^\alpha,
\end{equation*}
which is the special case $\beta=\alpha$, $b=b_0$, and $c=c_0$ of the operator $(1+|x|^\alpha)\Delta+b|x|^{\alpha-2}x\cdot\nabla-c|x|^\beta$ introduced in \cite{BGRT18}.
In the paper, the authors showed that if $d\geq3$, then for any $\lambda>0$ and $f\in L_p(\bR^d)$, the equation
\begin{equation*}
    \cA_{c_0}u-\lambda u=f
\end{equation*}
has a unique solution $u\in W_p^2(\bR^d)$ satisfying
\begin{equation} \label{eq11230020}
    |x|^\alpha u,\quad (1+|x|^{\alpha-1})\nabla u,\quad \psi D^2u\in L_p(\bR^d).
\end{equation}

We show that the case $c_0=\lambda$ is covered by Theorem \ref{thm_main_whole} $(i)$ provided that $\lambda$ is sufficiently large.
First, since $\alpha>2$, we have $\psi\in C^2(\bR^d)$ and
\begin{equation*}
    |\nabla\psi(x)|=\alpha|x|^{\alpha-1},\quad |\nabla^2\psi(x)|\leq N|x|^{\alpha-2},
\end{equation*}
where $N=N(d,\alpha)$.
Thus, $\psi$ satisfies Assumption \ref{as_psi} $(ii)$.
Next, if we take $c_0=\lambda>0$, then
\begin{equation*}
    \cA_\lambda u-\lambda u=\psi\Delta u+b_0|x|^{\alpha-2}x\cdot\nabla u-\lambda\psi u,
\end{equation*}
which is the left-hand side of \eqref{eq_nondiv} with
\begin{equation*}
    a^{ij}=\delta_{ij},\quad b^i(x)=\frac{b_0|x|^{\alpha-2}x^i}{1+|x|^\alpha},\quad c(x)=0.
\end{equation*}
Here, $b^i$ is bounded due to $|x|^{\alpha-1}\leq1+|x|^\alpha$.
Therefore, by Theorem \ref{thm_main_whole} $(i)$, for any $\lambda>\lambda_0$ and $f\in L_p(\bR^d)$, the equation
\begin{equation*}
    \cA_\lambda u-\lambda u=f
\end{equation*}
has a unique strong solution $u\in W_{p,\psi}^2(\bR^d)$.
Since $\psi\geq1$ and $1+|x|^{\alpha-1}\leq2\psi$, this solution belongs to $W_p^2(\bR^d)$ and satisfies \eqref{eq11230020}.

In addition to solvability, Theorem \ref{thm_main_whole} $(i)$ leads to the estimate \eqref{est_nondiv} with a constant $C$ independent of $\lambda$.
Moreover, our results hold for variable coefficients $a^{ij}$, bounded measurable lower-order coefficients, $A_p$ weights, mixed norms, and dimensions $d=1,2$.
\end{remark}

\subsection{Main results on the half-space}

\begin{definition} \label{def_half}
Let $1<p<\infty$, $\theta\in\bR$, and $w_1\in A_p(\bR)$. For $d=1$, define $\tilde{w}(x):=w_1(\ln x^1)$. For $d\geq2$, let $w_2\in A_p(\bR^{d-1})$ and define
\begin{equation*}
    \tilde{w}(x):=w_1(\ln x^1)w_2(x'),\quad x\in\bR_+^d.
\end{equation*}

\begin{enumerate}[$(i)$]
\item The space $L_{p,\theta}(\bR_+^d,\tilde{w})$ consists of measurable functions $g:\bR_+^d\to\bR$ such that
\begin{equation*}
    \|g\|_{L_{p,\theta}(\bR_+^d,\tilde{w})}:=\left(\int_{\bR_+^d}|g(x)|^p(x^1)^{\theta-1}\tilde{w}(x)dx\right)^{1/p}<\infty.
\end{equation*}
When $\tilde{w}\equiv1$, we write $L_{p,\theta}(\bR_+^d):=L_{p,\theta}(\bR_+^d,1)$.

\item The space $H_{p,\theta}^{1}(\bR_{+}^{d},\tilde{w})$ consists of functions $u\in W_{1,\text{loc}}^{1}(\bR_{+}^{d})$ with finite norm
\begin{equation*}
    \|u\|_{H_{p,\theta}^{1}(\bR_{+}^{d},\tilde{w})}
    :=\|u\|_{L_{p,\theta}(\bR_{+}^{d},\tilde{w})}+\left\|\left(|x^{1}u_{x^{1}}|^{2}+\sum_{i=2}^{d}|u_{x^{i}}|^{2}\right)^{1/2}\right\|_{L_{p,\theta}(\bR_{+}^{d},\tilde{w})}.
\end{equation*}
When $\tilde{w}\equiv1$, we write $H_{p,\theta}^{1}(\bR_+^d):=H_{p,\theta}^{1}(\bR_+^d,1)$.

\item The space $H_{p,\theta}^{2}(\bR_{+}^{d},\tilde{w})$ consists of functions $u\in W_{1,\text{loc}}^{2}(\bR_{+}^{d})$ with finite norm
\begin{align*}
    \|u\|_{H_{p,\theta}^{2}(\bR_{+}^{d},\tilde{w})}
    &:=\|u\|_{H_{p,\theta}^{1}(\bR_{+}^{d},\tilde{w})}
    \\
    &\quad+\left\|\left(|(x^{1})^{2}u_{x^{1}x^{1}}|^{2}+2\sum_{i=2}^{d}|x^{1}u_{x^{1}x^{i}}|^{2}+\sum_{i,j=2}^{d}|u_{x^{i}x^{j}}|^{2}\right)^{1/2}\right\|_{L_{p,\theta}(\bR_{+}^{d},\tilde{w})}.
\end{align*}
When $\tilde{w}\equiv1$, we write $H_{p,\theta}^{2}(\bR_+^d):=H_{p,\theta}^{2}(\bR_+^d,1)$.
\end{enumerate}
\end{definition}

In this subsection, we present our main results for equations on the half-space $\bR_{+}^{d}$.
Let $\bar{a}^{ij}$, $\bar{b}^{i}$, $\hat{b}^{i}$, and $\bar{c}$, with $i,j=1,\ldots,d$, be real-valued bounded measurable functions on $\bR_{+}^{d}$. Assume that the matrix $\bar{A}=(\bar{a}^{ij})$ satisfies Assumption~\ref{as_ellip} on $\bR_{+}^{d}$. For the non-divergence form equation, we may assume without loss of generality that $\bar{a}^{ij}=\bar{a}^{ji}$. For the divergence form equation, $\bar{A}$ may be nonsymmetric. Let $\bar{M}_{0}>0$ be a constant such that
\begin{equation} \label{eq:2.10}
    \operatorname*{ess\,sup}_{x\in\bR_{+}^{d}}\left(\sum_{i=1}^{d}\left(|\bar{b}^{i}(x)|+|\hat{b}^{i}(x)|\right)+|\bar{c}(x)|\right)\leq\bar{M}_{0}.
\end{equation}
For $\lambda>0$, we consider the non-divergence form equation
\begin{align} \label{eq_half_nondiv}
    \cM u-\lambda u&:=(x^{1})^{2}\bar{a}^{11}u_{x^{1}x^{1}}+2x^{1}\sum_{j=2}^{d}\bar{a}^{1j}u_{x^{1}x^{j}}+\sum_{i,j=2}^{d}\bar{a}^{ij}u_{x^{i}x^{j}} \nonumber
    \\
    &\quad+x^{1}\bar{b}^{1}u_{x^{1}}+\sum_{i=2}^{d}\bar{b}^{i}u_{x^{i}}+(\bar{c}-\lambda)u=g
\end{align}
and the divergence form equation
\begin{align} \label{eq_half_div}
    \cM^{\text{div}}u-\lambda u&:=D_{x^{1}}\left((x^{1})^{2}\bar{a}^{11}u_{x^{1}}+x^{1}\sum_{j=2}^{d}\bar{a}^{1j}u_{x^{j}}+x^{1}\hat{b}^{1}u\right)\nonumber
    \\
    &\quad+\sum_{i=2}^{d}D_{x^{i}}\left(x^{1}\bar{a}^{i1}u_{x^{1}}+\sum_{j=2}^{d}\bar{a}^{ij}u_{x^{j}}+\hat{b}^{i}u\right) \nonumber
    \\
    &\quad+x^{1}\bar{b}^{1}u_{x^{1}}+\sum_{i=2}^{d}\bar{b}^{i}u_{x^{i}}+(\bar{c}-\lambda)u \nonumber
    \\
    &=D_{x^{1}}(x^{1}g_{1})+\sum_{i=2}^{d}D_{x^{i}}g_{i}+g_{0}.
\end{align}

A function $u\in H_{p,\theta}^{2}(\bR_{+}^{d},\tilde{w})$ is called a strong solution of \eqref{eq_half_nondiv} if it satisfies \eqref{eq_half_nondiv} almost everywhere in $\bR_{+}^{d}$. A function $u\in H_{p,\theta}^{1}(\bR_{+}^{d},\tilde{w})$ is called a weak solution of \eqref{eq_half_div} if, for every $\varphi\in C_{c}^{\infty}(\bR_{+}^{d})$,
\begin{align} \label{eq_half_weak}
    &\int_{\bR_{+}^{d}}\left((x^{1})^{2}\bar{a}^{11}u_{x^{1}}+x^{1}\sum_{j=2}^{d}\bar{a}^{1j}u_{x^{j}}+x^{1}\hat{b}^{1}u\right)\varphi_{x^{1}} dx \\
    &\quad+\sum_{i=2}^{d}\int_{\bR_{+}^{d}}\left(x^{1}\bar{a}^{i1}u_{x^{1}}+\sum_{j=2}^{d}\bar{a}^{ij}u_{x^{j}}+\hat{b}^{i}u\right)\varphi_{x^{i}} dx \nonumber \\
    &\quad-\int_{\bR_{+}^{d}}\left(x^{1}\bar{b}^{1}u_{x^{1}}+\sum_{i=2}^{d}\bar{b}^{i}u_{x^{i}}+(\bar{c}-\lambda)u\right)\varphi dx \nonumber \\
    &=\int_{\bR_{+}^{d}}\left(x^{1}g_{1}\varphi_{x^{1}}+\sum_{i=2}^{d}g_{i}\varphi_{x^{i}}-g_{0}\varphi\right)dx. \nonumber
\end{align}

Let $\Phi$ be the Euler diffeomorphism of $\bR^d$ onto $\bR_+^d$,
\begin{equation*}
    \Phi(y):=(e^{y^1},y'), \quad \Phi^{-1}(x)=(\ln x^1,x'),
\end{equation*}
and let
\begin{equation} \label{eq11210057}
    A(y)=\left(a^{ij}(y)\right)_{i,j=1}^d, \quad y\in\bR^d,
\end{equation}
where $a^{ij}(y):=\bar{a}^{ij}(e^{y^1},y')$.
Then $u$ satisfies \eqref{eq_half_nondiv} in $\bR_+^d$ if and only if $\tilde{u}:=u\circ\Phi$ satisfies
\begin{equation*}
    a^{ij}\tilde{u}_{y^iy^j}+(\bar{b}^1\circ\Phi-a^{11})\tilde{u}_{y^1}+\sum_{i=2}^d(\bar{b}^i\circ\Phi)\tilde{u}_{y^i}+(\bar{c}\circ\Phi-\lambda)\tilde{u}=g\circ\Phi \quad \text{ in } \bR^d.
\end{equation*}
This equivalence follows from the chain rule \eqref{eq11231906} and \eqref{eq11231907}.
Thus, \eqref{eq_half_nondiv} reduces to a uniformly elliptic equation on $\bR^d$ with the leading coefficients $a^{ij}$, and the corresponding version of Assumption \ref{as_smo} can be formulated for $A$.
Similarly, \eqref{eq_half_div} can be transformed into a divergence form equation on $\bR^d$ with the same leading coefficients $a^{ij}$.

\begin{assumption}[$\delta$] \label{as_smo_half}
The matrix $A$ in \eqref{eq11210057} satisfies Assumption \ref{as_smo} ($\delta$) on $\bR^d$.
\end{assumption}

Now we state our main result in this subsection.

\begin{theorem} \label{thm_main_half}
Let $p\in(1,\infty)$, $\theta\in\bR$, $K_w\geq1$, and let $\tilde{w}$ be as in Definition \ref{def_half} with $[w_1]_{A_p(\bR)}\leq K_w$ and $[w_2]_{A_p(\bR^{d-1})}\leq K_w$. Suppose that $\left(a^{ij}(y)\right)_{i,j=1}^d$ satisfies Assumption \ref{as_ellip} on $\bR^d$ and that \eqref{eq:2.10} holds.
Then there exists $\delta=\delta(d,p,\nu_1,\nu_2,K_w)>0$ such that the following assertions hold whenever Assumption \ref{as_smo_half}($\delta$) holds for some $R_0>0$.

\begin{enumerate}[(i)]
\item \emph{(Non-divergence form)}
There exists $\lambda_0\geq1$, depending only on $d,p,\theta,\nu_1,\nu_2$, $\bar{M}_0,K_w$, and $R_0$, such that for any $\lambda>\lambda_0$ and $g\in L_{p,\theta}(\bR_+^d,\tilde{w})$, equation \eqref{eq_half_nondiv} has a unique strong solution $u\in H_{p,\theta}^2(\bR_+^d,\tilde{w})$ satisfying
\begin{align} \label{est_half_nondiv}
    &\left\|\left(|(x^{1})^{2}u_{x^{1}x^{1}}|^{2}+2\sum_{i=2}^{d}|x^{1}u_{x^{1}x^{i}}|^{2}+\sum_{i,j=2}^{d}|u_{x^{i}x^{j}}|^{2}\right)^{1/2}\right\|_{L_{p,\theta}(\bR_{+}^{d},\tilde{w})} \nonumber
    \\
    &\quad+\sqrt{\lambda}\left\|\left(|x^{1}u_{x^{1}}|^{2}+\sum_{i=2}^{d}|u_{x^{i}}|^{2}\right)^{1/2}\right\|_{L_{p,\theta}(\bR_{+}^{d},\tilde{w})}+\lambda\|u\|_{L_{p,\theta}(\bR_{+}^{d},\tilde{w})} \nonumber
    \\
    &\leq C\|g\|_{L_{p,\theta}(\bR_{+}^{d},\tilde{w})},
\end{align}
where $C>0$ depends only on $d,p,\theta,\nu_1,\nu_2$, and $K_w$.

\item \emph{(Divergence form)}
There exists $\lambda_0\geq1$, depending only on $d,p,\theta,\nu_1,\nu_2$, $\bar{M}_0,K_w$, and $R_0$, such that for any $\lambda>\lambda_0$ and $g_0,g_1,\dots,g_d\in L_{p,\theta}(\bR_+^d,\tilde{w})$, equation \eqref{eq_half_div} has a unique weak solution $u\in H_{p,\theta}^1(\bR_+^d,\tilde{w})$ satisfying
\begin{align} \label{est_half_div}
    &\left\|\left(|x^{1}u_{x^{1}}|^{2}+\sum_{i=2}^{d}|u_{x^{i}}|^{2}\right)^{1/2}\right\|_{L_{p,\theta}(\bR_{+}^{d},\tilde{w})}+\sqrt{\lambda}\|u\|_{L_{p,\theta}(\bR_{+}^{d},\tilde{w})} \nonumber
    \\
    &\leq C\left(\sum_{i=1}^{d}\|g_{i}\|_{L_{p,\theta}(\bR_{+}^{d},\tilde{w})}+\frac{1}{\sqrt{\lambda}}\|g_{0}\|_{L_{p,\theta}(\bR_{+}^{d},\tilde{w})}\right),
\end{align}
where $C>0$ depends only on $d,p,\theta,\nu_1,\nu_2$, and $K_w$.
\end{enumerate}
\end{theorem}

\begin{remark}
For $w_1\in A_p(\bR)$, the function $w_1(\ln x^1)$ in Theorem \ref{thm_main_half} is an $A_p$ weight on $(0,\infty)$. More precisely,
\begin{equation} \label{eq11210153}
    \left(\aint_Iw_1(\ln x^1)dx^1\right)\left(\aint_Iw_1(\ln x^1)^{-\frac{1}{p-1}}dx^1\right)^{p-1}\leq N(p) [w_1]_{A_p(\bR)}^3
\end{equation}
for every interval $I=(r_1,r_2)\subset(0,\infty)$.

To see this, first let $r_2\leq2r_1$. Then $e^{y^1}<2r_1$ for $y^1\in(\ln r_1,\ln r_2)$ and $r_2-r_1\geq r_1(\ln r_2-\ln r_1)$. Hence, for every nonnegative measurable function $h$ on $\bR$,
\begin{equation*}
    \aint_Ih(\ln x^1)dx^1=\frac{1}{r_2-r_1}\int_{\ln r_1}^{\ln r_2}h(y^1)e^{y^1}dy^1\leq\frac{2}{\ln r_2-\ln r_1}\int_{\ln r_1}^{\ln r_2}h(y^1)dy^1.
\end{equation*}
By considering $h=w_1$ and $h=w_1^{-1/(p-1)}$, we obtain \eqref{eq11210153} if $r_2\leq2r_1$.

Next, let $r_2>2r_1$ and $L:=\ln r_2$. Since $|I|\geq r_2/2$,
\begin{align*}
    \aint_Iw_1(\ln x^1)dx^1&\leq\frac{2}{r_2}\int_0^{r_2}w_1(\ln x^1)dx^1=2\int_{-\infty}^{L}w_1(y^1)e^{y^1-L}dy^1
    \\
    &\leq2\sum_{k=0}^{\infty}e^{-k}\int_{L-k-1}^{L-k}w_1(y^1)dy^1.
\end{align*}
For intervals $J\subset J'$, by H\"older's inequality and the $A_p$ condition on $J'$,
\begin{equation*}
    |J|^p\leq\int_Jw_1dy^1\left(\int_{J'}w_1^{-\frac{1}{p-1}}dy^1\right)^{p-1}\leq[w_1]_{A_p(\bR)}|J'|^p\frac{\int_Jw_1dy^1}{\int_{J'}w_1dy^1}.
\end{equation*}
Applying this with $J=(L-1,L)$ and $J'=(L-k-1,L)$, for $k=0,1,2,\dots$,
\begin{equation*}
    \int_{L-k-1}^{L-k}w_1(y^1)dy^1\leq\int_{L-k-1}^{L}w_1(y^1)dy^1\leq[w_1]_{A_p(\bR)}(k+1)^p\int_{L-1}^{L}w_1(y^1)dy^1.
\end{equation*}
Therefore,
\begin{align*}
    \aint_Iw_1(\ln x^1)dx^1&\leq2\sum_{k=0}^{\infty}e^{-k}\int_{L-k-1}^{L-k}w_1(y^1) dy^1
    \\
    &\leq2[w_1]_{A_p(\bR)}\left(\sum_{k=0}^{\infty}e^{-k}(k+1)^p\right)\int_{L-1}^{L}w_1(y^1) dy^1
    \\
    &\leq N[w_1]_{A_p(\bR)}\int_{L-1}^{L}w_1(y^1) dy^1,
\end{align*}
since $\sum_{k=0}^{\infty}e^{-k}(k+1)^p<\infty$.
Since $w_1^{-1/(p-1)}\in A_{p/(p-1)}(\bR)$ with characteristic $[w_1]_{A_p(\bR)}^{1/(p-1)}$, the same argument yields
\begin{equation*}
    \aint_Iw_1(\ln x^1)^{-\frac{1}{p-1}}dx^1\leq N[w_1]_{A_p(\bR)}^{\frac{1}{p-1}}\int_{L-1}^{L}w_1(y^1)^{-\frac{1}{p-1}}dy^1.
\end{equation*}
Combining the last two inequalities with the $A_p$ condition for $w_1$ on the unit interval $(L-1,L)$, we obtain \eqref{eq11210153}.
\end{remark}

\begin{remark}
As in Remark \ref{rem11182348}, Theorem \ref{thm_main_half} can be extended to mixed-norm spaces.
Let $\vec{p}$ and $\vec{w}$ be as in Remark \ref{rem11182348}, and define
\begin{equation*}
    \|g\|_{L_{\vec{p},\theta}(\bR_+^{d},\vec{w})}:=\|\psi(g\circ\Phi)\|_{L_{\vec{p}}(\bR^{d},\vec{w})}, \qquad \psi(y):=e^{\theta y^1/p_1}.
\end{equation*}
Equivalently, this defines a mixed norm on $\bR_+^d$ analogous to that in Remark~\ref{rem11182348}, with the weight $(x^1)^{\theta-1}w_1(\ln x^1)$ in the $x^1$-variable.
The spaces $H_{\vec{p},\theta}^{k}(\bR_+^{d},\vec{w})$, $k\in\{1,2\}$, are defined as in Definition \ref{def_half} with this norm.
Then, by repeating the proof of Theorem \ref{thm_main_half} with Remark \ref{rem11182348} in place of Theorem \ref{thm_main_whole}, one can check that Theorem \ref{thm_main_half} holds with $L_{\vec{p},\theta}(\bR_+^{d},\vec{w})$ and $H_{\vec{p},\theta}^{k}(\bR_+^{d},\vec{w})$ in place of $L_{p,\theta}(\bR_+^{d},\tilde{w})$ and $H_{p,\theta}^{k}(\bR_+^{d},\tilde{w})$, respectively.
\end{remark}

\section{\texorpdfstring{Examples of Admissible $\psi$ and a Counterexample}{Examples of admissible psi and a counterexample}} \label{sec_counter}

In this section, we discuss Assumption \ref{as_psi}.
In Subsection \ref{sec_log}, we rewrite the assumption in terms of $\ln{\psi}$ and present some examples of $\psi$ satisfying it, such as polynomial and exponential functions.
In Subsection \ref{sec_fail}, we show that Theorem \ref{thm_main_whole} does not hold in general without Assumption \ref{as_psi}.
More precisely, we prove that the Gaussian functions $\psi(x)=e^{\kappa|x|^2/2}$, $\kappa\neq0$, do not satisfy Assumption \ref{as_psi}.
For these functions, we prove that the uniqueness in Theorem \ref{thm_main_whole} $(i)$ fails if $\kappa<0$, and the existence fails if $\kappa>0$.

\subsection{Logarithmic potential and examples of admissible weights}\label{sec_log}

For a positive function $\psi\in C_{\text{loc}}^{0,1}(\bR^d)$, write $\phi=\ln\psi$. Then
\begin{equation*}
    \psi(x)=\exp(\phi(x)),\quad \phi\in C_{\text{loc}}^{0,1}(\bR^d).
\end{equation*}
If $\psi\in C_{\text{loc}}^{1,1}(\bR^d)$, then $\phi\in C_{\text{loc}}^{1,1}(\bR^d)$ as well, since $\psi$ is bounded away from zero on compact sets. The weak chain rule gives
\begin{equation} \label{eq11211053}
    \frac{\nabla\psi}{\psi}=\nabla\phi,\quad \frac{\nabla^2\psi}{\psi}=\nabla^2\phi+\nabla\phi\otimes\nabla\phi\quad\text{ a.e. in }\bR^d,
\end{equation}
where $(\nabla\phi\otimes\nabla\phi)_{ij}=\phi_{x^i}\phi_{x^j}$ and the second identity holds when $\psi\in C_{\text{loc}}^{1,1}(\bR^d)$.

\begin{proposition} \label{prop11211054}
Let $\psi\in C_{\text{loc}}^{0,1}(\bR^d)$ be a positive function and $\phi:=\ln\psi$.

\begin{enumerate}[(i)]
\item Assumption \ref{as_psi} $(i)$ holds if and only if
\begin{equation*}
    \|\nabla\phi\|_{L_\infty(\bR^d)}\leq K_\psi.
\end{equation*}

\item Let $\psi\in C_{\text{loc}}^{1,1}(\bR^d)$. If Assumption \ref{as_psi} $(ii)$ holds, then
\begin{equation*}
    \|\nabla\phi\|_{L_\infty(\bR^d)}\leq K_\psi,\qquad \|\nabla^2\phi\|_{L_\infty(\bR^d)}\leq K_\psi+K_\psi^2.
\end{equation*}
Conversely, if
\begin{equation*}
    \mathop{\text{ess\,sup}}_{x\in\bR^d}\left(|\nabla\phi(x)|+|\nabla^2\phi(x)|\right)\leq M_\phi
\end{equation*}
for some constant $M_\phi\geq0$, then Assumption \ref{as_psi} $(ii)$ holds with $K_\psi=M_\phi+M_\phi^2$.

\item Under Assumption \ref{as_psi} $(i)$, we have
\begin{equation} \label{eq1121529}
    e^{-K_\psi|x-y|}\psi(y)\leq\psi(x)\leq e^{K_\psi|x-y|}\psi(y)
\end{equation}
for all $x,y\in\bR^d$.
\end{enumerate}
\end{proposition}

\begin{proof}
$(i)$ By the first identity in \eqref{eq11211053}, we have $|\nabla\psi|/\psi=|\nabla\phi|$ a.e. in $\bR^d$, which proves the desired claim.

$(ii)$ Suppose that Assumption \ref{as_psi} $(ii)$ holds. Then, by \eqref{eq11211053} and the identity $|\nabla\phi\otimes\nabla\phi|=|\nabla\phi|^2$, we have
\begin{align*}
    |\nabla\phi|&=\frac{|\nabla\psi|}{\psi}\leq K_\psi,
    \\
    |\nabla^2\phi|&\leq\frac{|\nabla^2\psi|}{\psi}+|\nabla\phi|^2\leq K_\psi+K_\psi^2
\end{align*}
a.e. in $\bR^d$. For the converse, again by \eqref{eq11211053},
\begin{equation*}
    \frac{|\nabla\psi|}{\psi}+\frac{|\nabla^2\psi|}{\psi}\leq|\nabla\phi|+|\nabla^2\phi|+|\nabla\phi|^2\leq M_\phi+M_\phi^2
\end{equation*}
a.e. in $\bR^d$.

$(iii)$ By $(i)$, $\phi$ is Lipschitz continuous on $\bR^d$ and
\begin{equation*}
    |\phi(x)-\phi(y)|\leq K_\psi|x-y|
\end{equation*}
for all $x,y\in\bR^d$. Since $\psi(x)/\psi(y)=e^{\phi(x)-\phi(y)}$, we obtain \eqref{eq1121529}.
The proposition is proved.
\end{proof}

\begin{proposition} \label{prop11221554}
Suppose that both $\psi_1$ and $\psi_2$ satisfy condition $(i)$, or both satisfy condition $(ii)$, of Assumption \ref{as_psi}, with constants $K_{\psi_1},K_{\psi_2}$.

\begin{enumerate}[(i)]
\item For every $\alpha,\beta\in\bR$, the function $\psi=\psi_1^\alpha\psi_2^\beta$ satisfies the same assumption, with a constant depending only on $\alpha,\beta,K_{\psi_1}$, and $K_{\psi_2}$.

\item For every $c_1,c_2>0$, the function $\psi=c_1\psi_1+c_2\psi_2$ satisfies the same assumption with $K_\psi=\max(K_{\psi_1},K_{\psi_2})$.
\end{enumerate}
\end{proposition}

\begin{proof}
For $(i)$, let $\phi_1:=\ln\psi_1$, $\phi_2:=\ln\psi_2$, and $\phi:=\ln\psi$, so that
\begin{equation*}
    \phi=\alpha\phi_1+\beta\phi_2.
\end{equation*}
Since $\phi_1$ and $\phi_2$ have the same local regularity as $\psi_1$ and $\psi_2$, we have $\psi=e^{\phi}\in C_{\text{loc}}^{0,1}(\bR^d)$, and $\psi\in C_{\text{loc}}^{1,1}(\bR^d)$ in the second-order case.
If $\psi_1$ and $\psi_2$ satisfy Assumption \ref{as_psi} $(i)$, then by Proposition \ref{prop11211054} $(i)$,
\begin{equation*}
    \|\nabla\phi\|_{L_\infty(\bR^d)}\leq|\alpha|K_{\psi_1}+|\beta|K_{\psi_2}.
\end{equation*}
Hence, again by Proposition \ref{prop11211054} $(i)$, $\psi$ satisfies Assumption \ref{as_psi} $(i)$ with $K_\psi=|\alpha|K_{\psi_1}+|\beta|K_{\psi_2}$.
If $\psi_1$ and $\psi_2$ satisfy Assumption \ref{as_psi} $(ii)$, then by Proposition \ref{prop11211054} $(ii)$,
\begin{equation*}
    \mathop{\text{ess\,sup}}_{x\in\bR^d}\left(|\nabla\phi(x)|+|\nabla^2\phi(x)|\right)\leq|\alpha|(2K_{\psi_1}+K_{\psi_1}^2)+|\beta|(2K_{\psi_2}+K_{\psi_2}^2)=:M_\phi,
\end{equation*}
and the converse part of Proposition \ref{prop11211054} $(ii)$ shows that $\psi$ satisfies Assumption \ref{as_psi} $(ii)$ with $K_\psi=M_\phi+M_\phi^2$.

For $(ii)$, note that $\psi=c_1\psi_1+c_2\psi_2$ is positive and has the same local regularity as $\psi_1$ and $\psi_2$.
If $\psi_1$ and $\psi_2$ satisfy Assumption \ref{as_psi} $(ii)$, then
\begin{align*}
    |\nabla\psi|+|\nabla^2\psi|&\leq c_1\left(|\nabla\psi_1|+|\nabla^2\psi_1|\right)+c_2\left(|\nabla\psi_2|+|\nabla^2\psi_2|\right)
    \\
    &\leq c_1K_{\psi_1}\psi_1+c_2K_{\psi_2}\psi_2
    \\
    &\leq\max(K_{\psi_1},K_{\psi_2})\psi
\end{align*}
a.e. in $\bR^d$, which proves the desired claim.
The case of Assumption \ref{as_psi} $(i)$ is proved in the same way without the second-order derivatives.
The proposition is proved.
\end{proof}

\begin{example}
We first present examples of exponential functions satisfying Assumption \ref{as_psi}.
Let $c=(c_1,\ldots,c_d)\in\bR^d$ and
\begin{equation*}
    \psi(x)=e^{c\cdot x}.
\end{equation*}
Then $\phi(x):=\ln\psi(x)=c\cdot x$, and thus $\nabla\phi=c$ and $\nabla^2\phi=0$.
By Proposition \ref{prop11211054}, $\psi$ satisfies Assumption \ref{as_psi} $(i)$ with $K_\psi=|c|$ and Assumption \ref{as_psi} $(ii)$ with $K_\psi=|c|+|c|^2$.
If $c\neq0$, then $\psi$ grows exponentially as $c\cdot x\to\infty$ and decays exponentially as $c\cdot x\to-\infty$.
Moreover, by Proposition \ref{prop11221554}, the functions $\cosh(c\cdot x)$ and $1/\cosh(c\cdot x)$ also satisfy Assumption \ref{as_psi}.
Lastly, for $\kappa\in\bR$, the function $\psi(x)=e^{\kappa|x|}$ satisfies Assumption \ref{as_psi} $(i)$ with $K_\psi=|\kappa|$, which is sufficient for divergence form equations.
Note that this function is not in $C_{\text{loc}}^{1,1}(\bR^d)$ unless $\kappa=0$.
\end{example}

\begin{example}
Next, we consider functions with polynomial growth or decay.
For $k\in\bR$, let
\begin{equation*}
    \psi(x)=(1+|x|^2)^{k/2}.
\end{equation*}
Then $\phi(x):=\ln\psi(x)=\frac{k}{2}\ln(1+|x|^2)$, and
\begin{equation*}
    \nabla\phi(x)=\frac{kx}{1+|x|^2},\qquad \phi_{x^i x^j}(x)=\frac{k\delta_{ij}}{1+|x|^2}-\frac{2kx^i x^j}{(1+|x|^2)^2}.
\end{equation*}
Since $|\nabla\phi|\leq |k|/2$ and $|\nabla^2\phi|\leq |k|\sqrt{d}$, by Proposition \ref{prop11211054}, $\psi$ satisfies both conditions in Assumption \ref{as_psi} for every $k\in\bR$.
We remark that $\psi^p\in A_p(\bR^d)$ if and only if $-d/p<k<d(p-1)/p$ (cf. \cite[Example 7.1.7]{G14}).
Thus, polynomial weights beyond the Muckenhoupt class are also admissible under Assumption \ref{as_psi}.
\end{example}

\begin{example}
Lastly, we consider
\begin{equation*}
    \psi(x)=\exp(\kappa\langle x\rangle^\beta),
\end{equation*}
where $\kappa\in\bR$, $\beta\in[0,1]$, and $\langle x\rangle:=(1+|x|^2)^{1/2}$.
Then $\phi(x):=\ln\psi(x)=\kappa\langle x\rangle^\beta$, and
\begin{equation*}
    \nabla\phi(x)=\kappa\beta\langle x\rangle^{\beta-2}x,\qquad \phi_{x^i x^j}(x)=\kappa\beta\langle x\rangle^{\beta-2}\delta_{ij}+\kappa\beta(\beta-2)\langle x\rangle^{\beta-4}x^i x^j.
\end{equation*}
Since $\beta\leq1$, by Proposition \ref{prop11211054}, one can see that both $\nabla\phi$ and $\nabla^2\phi$ are bounded, and thus $\psi$ satisfies both conditions in Assumption \ref{as_psi}.
In particular, $\exp(\kappa\langle x\rangle)$ grows exponentially if $\kappa>0$ and decays exponentially if $\kappa<0$.

Moreover, by Proposition \ref{prop11221554} $(i)$, the function
\begin{equation*}
    \psi(x)=(1+|x|^2)^{k/2}\exp\left(c\cdot x+\kappa\langle x\rangle^\beta\right)
\end{equation*}
also satisfies Assumption \ref{as_psi} for any $k,\kappa\in\bR$, $c\in\bR^d$, and $\beta\in[0,1]$.
In particular, if $\beta=1$ and $\kappa+|c|<0$, then $\psi$ decays exponentially in every direction.
\end{example}

\subsection{Failure of unique solvability for Gaussian functions} \label{sec_fail}

In this subsection, we show that Theorem \ref{thm_main_whole} $(i)$ does not hold for the Gaussian functions
\begin{equation*}
    \psi(x)=e^{\kappa|x|^2/2},\quad \kappa\neq0.
\end{equation*}
Note that $\psi$ is smooth and positive, but $\nabla\psi/\psi=\kappa x$ is unbounded.
Thus, $\psi$ does not satisfy Assumption \ref{as_psi}.
We consider the equation
\begin{equation} \label{eq11231135}
    \psi\Delta u-\lambda\psi u=f \quad \text{ in }\bR^d,
\end{equation}
which is \eqref{eq_nondiv} with $(a^{ij})_{i,j=1}^d=I_d$ and $b^i=c=0$.
Obviously, these coefficients satisfy Assumptions \ref{as_ellip} and \ref{as_smo}($\delta$) for any $\delta>0$.

\begin{proposition} \label{prop11231135}
Let $d\geq1$, $p\in(1,\infty)$, $\lambda>0$, and $\psi(x)=e^{\kappa|x|^2/2}$ with $\kappa\neq0$.

\begin{enumerate}[$(i)$]
\item If $\kappa<0$, then $u(x):=e^{\sqrt{\lambda}x^1}$ belongs to $W_{p,\psi}^2(\bR^d)$ and is a strong solution to \eqref{eq11231135} with $f=0$.
In particular, strong solutions to \eqref{eq11231135} in $W_{p,\psi}^2(\bR^d)$ are not unique.

\item If $\kappa>0$, $f\in L_p(\bR^d)$, and \eqref{eq11231135} has a strong solution $u\in W_{p,\psi}^2(\bR^d)$, then
\begin{equation} \label{eq11231136}
    \int_{\bR^d}f(x)\psi(x)^{-1}e^{\sqrt{\lambda}x^1}dx=0.
\end{equation}
In particular, if $f\in L_p(\bR^d)$, $f\geq0$, and $f\not\equiv0$, then \eqref{eq11231135} has no strong solution in $W_{p,\psi}^2(\bR^d)$.
\end{enumerate}
\end{proposition}

\begin{proof}
$(i)$ Let $\kappa<0$ and $u(x)=e^{\sqrt{\lambda}x^1}$.
Then $u_{x^1}=\sqrt{\lambda}u$ and $u_{x^1x^1}=\lambda u$, and the other first and second order derivatives of $u$ are zero.
In particular, $\Delta u=\lambda u$, and thus $u$ satisfies \eqref{eq11231135} with $f=0$.
Moreover, since $\kappa<0$,
\begin{equation*}
    \psi(x)u(x)=e^{\kappa|x|^2/2+\sqrt{\lambda}x^1}\in L_p(\bR^d).
\end{equation*}
Similarly, one can show that $\psi\nabla u$ and $\psi D^2u$ belong to $L_p(\bR^d)$, which means that $u\in W_{p,\psi}^2(\bR^d)$.
Thus, the uniqueness result does not hold.

$(ii)$ Let $\kappa>0$, and let $u\in W_{p,\psi}^2(\bR^d)$ be a strong solution to \eqref{eq11231135} with $f\in L_p(\bR^d)$.
Let $h(x):=e^{\sqrt{\lambda}x^1}$ and $p':=p/(p-1)$.
Then $\Delta h=\lambda h$, and since $\kappa>0$,
\begin{equation} \label{eq11231137}
    \psi(x)^{-1}h(x)=e^{-\kappa|x|^2/2+\sqrt{\lambda}x^1}\in L_{p'}(\bR^d).
\end{equation}
Take $\zeta\in C_c^\infty(B_2)$ such that $\zeta=1$ on $B_1$, and let $\zeta_n(x):=\zeta(x/n)$ for $n\in\bN$.
Since $u\in W_{1,\text{loc}}^2(\bR^d)$ and $h\zeta_n\in C_c^\infty(\bR^d)$, by integration by parts,
\begin{align} \label{eq11231138}
    \int_{\bR^d}f\psi^{-1}h\zeta_n dx &= \int_{\bR^d}(\Delta u-\lambda u)h\zeta_n dx \nonumber
    \\
    &= \int_{\bR^d}u\left(\Delta(h\zeta_n)-\lambda h\zeta_n\right)dx = \int_{\bR^d}u\left(2\nabla h\cdot\nabla\zeta_n+h\Delta\zeta_n\right)dx.
\end{align}
Since $|\nabla h|=\sqrt{\lambda}h$ and $|\nabla\zeta_n|+|\Delta\zeta_n|\leq N/n$, by H\"older's inequality and \eqref{eq11231137},
\begin{align*}
    \left|\int_{\bR^d}u\left(2\nabla h\cdot\nabla\zeta_n+h\Delta\zeta_n\right)dx\right| &\leq \frac{N}{n}\int_{\bR^d}|\psi u|\psi^{-1}h dx
    \\
    &\leq \frac{N}{n}\|\psi u\|_{L_p(\bR^d)}\|\psi^{-1}h\|_{L_{p'}(\bR^d)}\to0
\end{align*}
as $n\to\infty$, where $N$ is independent of $n$.
On the other hand, $f\psi^{-1}h\in L_1(\bR^d)$ by H\"older's inequality and \eqref{eq11231137}.
Hence, by the dominated convergence theorem, the left-hand side of \eqref{eq11231138} converges to the left-hand side of \eqref{eq11231136} as $n\to\infty$.
Thus, we get \eqref{eq11231136}.

Lastly, if $f\geq0$ and $f\not\equiv0$, then the left-hand side of \eqref{eq11231136} is positive since $\psi^{-1}h>0$.
Therefore, \eqref{eq11231135} has no strong solution in $W_{p,\psi}^2(\bR^d)$ for such $f$.
The proposition is proved.
\end{proof}

\begin{remark}
The proof of Proposition \ref{prop11231135} relies only on the integrability of $\psi e^{\sqrt{\lambda}x^1}$ when $\kappa<0$, and that of $\psi^{-1}e^{\sqrt{\lambda}x^1}$ when $\kappa>0$.
Thus, the same results hold for $\psi(x)=\exp(\kappa\langle x\rangle^\beta)$ with $\beta>1$ and $\kappa\neq0$.
\end{remark}

\section{Properties of Weighted Sobolev Spaces} \label{sec_func}

In this section, we present norm equivalences, density, and Sobolev embeddings in the space $W_{p,\psi}^k(\bR^d,w)$. We also treat the boundary-weighted spaces on $\bR_+^d$.

\subsection{\texorpdfstring{$\psi$-weighted Sobolev spaces on the whole space $\bR^d$}{Weighted Sobolev spaces on the whole space}}

We first record some identities which follow from the product rule.
Let $\psi\in C_{\text{loc}}^{0,1}(\bR^d)$ be a positive function, and for $u\in W_{1,\text{loc}}^1(\bR^d)$, denote $v:=\psi u$.
Since $v_{x^i}=\psi u_{x^i}+\psi_{x^i}u$, we have
\begin{equation} \label{eq11231425}
    \psi u_{x^i}=v_{x^i}-\frac{\psi_{x^i}}{\psi}v,\qquad v_{x^i}=\psi u_{x^i}+\frac{\psi_{x^i}}{\psi}(\psi u)
\end{equation}
a.e.\ in $\bR^d$.
If, in addition, $\psi\in C_{\text{loc}}^{1,1}(\bR^d)$ and $u\in W_{1,\text{loc}}^2(\bR^d)$, then
\begin{equation} \label{eq11231426}
    v_{x^i x^j}=\psi u_{x^i x^j}+\frac{\psi_{x^i}}{\psi}(\psi u_{x^j})+\frac{\psi_{x^j}}{\psi}(\psi u_{x^i})+\frac{\psi_{x^i x^j}}{\psi}(\psi u)
\end{equation}
a.e.\ in $\bR^d$.
Combining this with \eqref{eq11231425}, we also get
\begin{equation} \label{eq11231427}
    \psi u_{x^i x^j}=v_{x^i x^j}-\frac{\psi_{x^i}}{\psi}v_{x^j}-\frac{\psi_{x^j}}{\psi}v_{x^i}+\left(\frac{2\psi_{x^i}\psi_{x^j}}{\psi^2}-\frac{\psi_{x^i x^j}}{\psi}\right)v.
\end{equation}

\begin{lemma} \label{lem11231408}
Let $p\in(1,\infty)$ and $w\in A_p(\bR^d)$.
For $u\in W_{1,\text{loc}}^1(\bR^d)$, denote $v:=\psi u$.

\begin{enumerate}[(i)]
\item Under Assumption \ref{as_psi} $(i)$, $u\in W_{p,\psi}^1(\bR^d,w)$ if and only if $v\in W_p^1(\bR^d,w)$. For every $\lambda\geq1$,
\begin{align} \label{eq11231437}
    &C_1\left(\|\nabla v\|_{L_p(\bR^d,w)}+\sqrt{\lambda}\|v\|_{L_p(\bR^d,w)}\right) \nonumber
    \\
    &\quad\leq\|\psi\nabla u\|_{L_p(\bR^d,w)}+\sqrt{\lambda}\|\psi u\|_{L_p(\bR^d,w)} \nonumber
    \\
    &\quad\leq C_2\left(\|\nabla v\|_{L_p(\bR^d,w)}+\sqrt{\lambda}\|v\|_{L_p(\bR^d,w)}\right).
\end{align}
\item Under Assumption \ref{as_psi} $(ii)$, $u\in W_{p,\psi}^2(\bR^d,w)$ if and only if $v\in W_p^2(\bR^d,w)$. For every $\lambda\geq1$,
\begin{align} \label{eq11231438}
    &C_1\left(\|D^2v\|_{L_p(\bR^d,w)}+\sqrt{\lambda}\|\nabla v\|_{L_p(\bR^d,w)}+\lambda\|v\|_{L_p(\bR^d,w)}\right) \nonumber
    \\
    &\quad\leq\|\psi D^2u\|_{L_p(\bR^d,w)}+\sqrt{\lambda}\|\psi\nabla u\|_{L_p(\bR^d,w)}+\lambda\|\psi u\|_{L_p(\bR^d,w)} \nonumber
    \\
    &\quad\leq C_2\left(\|D^2v\|_{L_p(\bR^d,w)}+\sqrt{\lambda}\|\nabla v\|_{L_p(\bR^d,w)}+\lambda\|v\|_{L_p(\bR^d,w)}\right).
\end{align}
\end{enumerate}
Here, the constants $C_1,C_2>0$ depend only on $d,K_\psi$.
In particular, under the corresponding assumptions for each $k\in\{1,2\}$, we have
\begin{equation} \label{eq11231433}
    C_1\|v\|_{W_p^k(\bR^d,w)}\leq\|u\|_{W_{p,\psi}^k(\bR^d,w)}\leq C_2\|v\|_{W_p^k(\bR^d,w)}.
\end{equation}
\end{lemma}

\begin{proof}
For $(i)$, the triangle inequality, \eqref{eq11181438}, and \eqref{eq11231425} yield
\begin{align*}
    \|\psi\nabla u\|_{L_p(\bR^d,w)}&\leq\|\nabla v\|_{L_p(\bR^d,w)}+K_\psi\|v\|_{L_p(\bR^d,w)},
    \\
    \|\nabla v\|_{L_p(\bR^d,w)}&\leq\|\psi\nabla u\|_{L_p(\bR^d,w)}+K_\psi\|\psi u\|_{L_p(\bR^d,w)}.
\end{align*}
These together with $v=\psi u$ and $\lambda\geq1$ lead to \eqref{eq11231437}.

For $(ii)$, by \eqref{eq11231426} and \eqref{eq11231427},
\begin{align*}
    \|\psi D^2u\|_{L_p(\bR^d,w)} &\leq\|D^2v\|_{L_p(\bR^d,w)}+2K_\psi\|\nabla v\|_{L_p(\bR^d,w)}
    \\
    &\quad+(2K_\psi^2+K_\psi)\|v\|_{L_p(\bR^d,w)},
\end{align*}
and
\begin{align*}
    \|D^2v\|_{L_p(\bR^d,w)}&\leq\|\psi D^2u\|_{L_p(\bR^d,w)}+2K_\psi\|\psi\nabla u\|_{L_p(\bR^d,w)}
    \\
    &\quad+K_\psi\|\psi u\|_{L_p(\bR^d,w)},
\end{align*}
which proves \eqref{eq11231438}.

Finally, \eqref{eq11231433} follows by taking $\lambda=1$ in \eqref{eq11231437} and \eqref{eq11231438}.
The lemma is proved.
\end{proof}

\begin{proposition} \label{prop11231952}
Let $p\in(1,\infty)$, $w\in A_p(\bR^d)$, and $k\in\{1,2\}$. Suppose that Assumption \ref{as_psi} $(i)$ holds for $k=1$, and Assumption \ref{as_psi} $(ii)$ holds for $k=2$.
Then $W_{p,\psi}^k(\bR^d,w)$ is a Banach space. Moreover, $C_c^\infty(\bR^d)$ is dense in $W_{p,\psi}^k(\bR^d,w)$.
\end{proposition}

\begin{proof}
We first establish the completeness of $W_{p,\psi}^k(\bR^d,w)$. Recall that $W_p^k(\bR^d,w)$ is a Banach space. By Lemma \ref{lem11231408}, the map $u\mapsto\psi u$ is a bounded linear isomorphism from $W_{p,\psi}^k(\bR^d,w)$ onto $W_p^k(\bR^d,w)$. Hence, the desired result follows.

Next, we deal with the density result. Let $u\in W_{p,\psi}^k(\bR^d,w)$ and $v=\psi u$. Choose $\zeta\in C_c^\infty(B_2)$ such that $0\leq\zeta\leq1$ and $\zeta=1$ on $B_1$, and let $\zeta_n(x):=\zeta(x/n)$.
Since $\|\nabla\zeta_n\|_{L_\infty(\bR^d)}\leq Cn^{-1}$ and $\|D^2\zeta_n\|_{L_\infty(\bR^d)}\leq Cn^{-2}$, by the product rule and the dominated convergence theorem, we see that $\zeta_n v\to v$ in $W_p^k(\bR^d,w)$.
Thus, $u_n:=\zeta_nu$ has compact support and
\begin{equation*}
    \|u_n-u\|_{W_{p,\psi}^k(\bR^d,w)}\leq C_2\|\zeta_n v-v\|_{W_p^k(\bR^d,w)}\to0
\end{equation*}
as $n\to \infty$, where $C_2$ is taken from \eqref{eq11231433}.

For fixed $n$, $\psi$ is bounded away from zero on $\overline{B_{2n}}$, so $u_n\in W_p^k(\bR^d,w)$.
Take a nonnegative function $\eta\in C_c^\infty(B_1)$ with $\int_{\bR^d}\eta(x)dx=1$, and for $\epsilon\in(0,1)$, let
\begin{equation*}
    \eta_\epsilon(x):=\epsilon^{-d}\eta(x/\epsilon),\quad u_{n,\epsilon}:=u_n*\eta_\epsilon.
\end{equation*}
Then $u_{n,\epsilon}\in C_c^\infty(B_{2n+1})$, and $D^\alpha u_{n,\epsilon}=(D^\alpha u_n)*\eta_\epsilon$ for any multi-index $\alpha$ with $|\alpha|\leq k$.
We claim that for any $g\in L_p(\bR^d,w)$,
\begin{equation} \label{eq11232018}
    \|g*\eta_\epsilon-g\|_{L_p(\bR^d,w)}\to0
\end{equation}
as $\epsilon\to0$.
Since $\eta_\epsilon$ is supported in $B_\epsilon$ and $\eta_\epsilon\leq\epsilon^{-d}\|\eta\|_{L_\infty(\bR^d)}$, for any $x\in\bR^d$,
\begin{align*}
    |g*\eta_\epsilon(x)| &\leq \int_{B_\epsilon(x)}|g(y)|\eta_\epsilon(x-y)dy
    \\
    &\leq \|\eta\|_{L_\infty(\bR^d)}|B_1|\aint_{B_\epsilon(x)}|g(y)|dy \leq N\bM g(x),
\end{align*}
where $N=N(d,\eta)$ and
\begin{equation*}
    \bM g(x):=\sup_{B\ni x}\aint_B|g(y)|dy
\end{equation*}
is the Hardy-Littlewood maximal function of $g$.
Thus,
\begin{equation*}
    |g*\eta_\epsilon-g|\leq N\bM g+|g|.
\end{equation*}
Since $w\in A_p(\bR^d)$, the maximal operator is bounded on $L_p(\bR^d,w)$ (see \cite[Theorem 2.2]{DK18}), and thus the right-hand side belongs to $L_p(\bR^d,w)$.
Moreover, by the Lebesgue differentiation theorem, $g*\eta_\epsilon\to g$ a.e.\ in $\bR^d$ as $\epsilon\to0$.
Therefore, the dominated convergence theorem yields \eqref{eq11232018}.

Applying \eqref{eq11232018} to $g=D^\alpha u_n$ with $|\alpha|\leq k$, we have $u_{n,\epsilon}\to u_n$ in $W_p^k(\bR^d,w)$ as $\epsilon\to0$.
Since $u_{n,\epsilon}$ and $u_n$ are supported in $B_{2n+1}$, this implies
\begin{equation*}
    \|u_{n,\epsilon}-u_n\|_{W_{p,\psi}^k(\bR^d,w)}\leq\left(\sup_{B_{2n+1}}\psi\right)\|u_{n,\epsilon}-u_n\|_{W_p^k(\bR^d,w)}\to0
\end{equation*}
as $\epsilon\to0$.
Hence, for each $n$, we can take $\epsilon_n\in(0,1)$ such that $\|u_{n,\epsilon_n}-u_n\|_{W_{p,\psi}^k(\bR^d,w)}\leq1/n$.
Then $u_{n,\epsilon_n}\in C_c^\infty(\bR^d)$ and $u_{n,\epsilon_n}\to u$ in $W_{p,\psi}^k(\bR^d,w)$ as $n\to\infty$.
The proposition is proved.
\end{proof}

\begin{remark}
Let $k\in\{1,2\}$, and suppose that Assumption \ref{as_psi} $(i)$ holds for $k=1$, and Assumption \ref{as_psi} $(ii)$ holds for $k=2$.
By Lemma \ref{lem11231408}, $\psi u\in W_p^k(\bR^d)$ for any $u\in W_{p,\psi}^k(\bR^d)$.
Thus, the classical Sobolev embedding theorems can be applied to $\psi u$.
For instance, if $kp>d$, then $\psi u$ is bounded and continuous, and
\begin{equation*}
    |u(x)|\leq C\|u\|_{W_{p,\psi}^k(\bR^d)}\psi(x)^{-1},\quad x\in\bR^d,
\end{equation*}
where $C=C(d,p,K_\psi)$, which presents a pointwise bound for the solutions in Theorem \ref{thm_main_whole} with $w\equiv1$.
In particular, if $\psi(x)=\exp(\kappa\langle x\rangle)$ with $\kappa>0$, then the solutions decay exponentially as $|x|\to\infty$.
\end{remark}

We next show that the norm equivalence \eqref{eq11231433} may fail without Assumption \ref{as_psi}, even when $w\equiv1$.

\begin{proposition} \label{prop11231919}
Let $d\geq1$, $p\in(1,\infty)$, and $\psi(x)=e^{\kappa|x|^2/2}$ with $\kappa\neq0$.
Then there exists a sequence $u_n\in C_c^\infty(\bR^d)$ such that for $k=1,2$,
\begin{equation} \label{eq11231947}
    \sup_n\|\psi u_n\|_{W_p^k(\bR^d)}<\infty, \quad \|u_n\|_{W_{p,\psi}^k(\bR^d)}\to\infty \quad\text{ as } n\to\infty.
\end{equation}
In particular, for each $k\in\{1,2\}$, there is no constant $C>0$ such that
\begin{equation*}
    \|u\|_{W_{p,\psi}^k(\bR^d)}\leq C\|\psi u\|_{W_p^k(\bR^d)}
\end{equation*}
for all $u\in C_c^\infty(\bR^d)$.
\end{proposition}

\begin{proof}
Let $\eta\in C_c^\infty(B_1)$ such that $\|\eta\|_{L_p(\bR^d)}=1$, and for $n\in\bN$, denote
\begin{equation*}
   v_n(x):=\eta(x-x_n), \quad u_n(x):=\psi(x)^{-1}v_n(x),
\end{equation*}
where $x_n:=ne_1$ with the first coordinate vector $e_1$.
Then $u_n\in C_c^\infty(\bR^d)$ and
\begin{equation} \label{eq11231946}
    \|\psi u_n\|_{W_p^k(\bR^d)}=\|\eta\|_{W_p^k(\bR^d)},\quad k=1,2.
\end{equation}
Since $\nabla\psi/\psi=\kappa x$, by \eqref{eq11231425},
\begin{equation*}
    \psi\nabla u_n=\nabla v_n-\kappa xv_n.
\end{equation*}
Note that $|x|\geq n-1$ on the support of $v_n$.
Thus,
\begin{equation*}
    \|\psi\nabla u_n\|_{L_p(\bR^d)}\geq|\kappa|(n-1)-\|\nabla\eta\|_{L_p(\bR^d)}\to\infty
\end{equation*}
as $n\to\infty$.
This and \eqref{eq11231946} prove \eqref{eq11231947}.
The proposition is proved.
\end{proof}

\begin{remark}
The same result holds for $\psi(x)=\exp(\kappa\langle x\rangle^\beta)$ with $\beta>1$ and $\kappa\neq0$.
Indeed, let $u_n$ and $v_n$ be the functions in the proof of Proposition \ref{prop11231919}.
Then $\|\psi u_n\|_{W_p^k(\bR^d)}=\|\eta\|_{W_p^k(\bR^d)}$ for $k=1,2$, and for sufficiently large $n$,
\begin{equation*}
    \frac{|\nabla\psi(x)|}{\psi(x)}=|\kappa|\beta\langle x\rangle^{\beta-2}|x|\geq cn^{\beta-1},\quad x\in B_1(x_n),
\end{equation*}
where $c>0$ depends only on $\kappa$ and $\beta$.
Thus, by \eqref{eq11231425},
\begin{equation*}
    \|\psi\nabla u_n\|_{L_p(\bR^d)}\geq cn^{\beta-1}-\|\nabla\eta\|_{L_p(\bR^d)}\to\infty
\end{equation*}
as $n\to\infty$.
\end{remark}

\subsection{Boundary-weighted Sobolev spaces on the half-space}

In this subsection, we establish a connection between the spaces on $\bR_+^d$ defined in Definition \ref{def_half} and those on $\bR^d$ defined in Definition \ref{def_space}.

Recall the Euler diffeomorphism
\begin{equation*}
    x=\Phi(y):=(e^{y^1},y'),\qquad y=\Phi^{-1}(x)=(\ln x^1,x').
\end{equation*}
For a function $u$ on $\bR_+^d$, we denote $\tilde{u}:=u\circ\Phi$, that is, $\tilde{u}(y)=u(e^{y^1},y')$.
By the chain rule, for $x=\Phi(y)$,
\begin{equation} \label{eq11231906}
    x^1u_{x^1}(x)=\tilde{u}_{y^1}(y), \quad (x^1)^2u_{x^1x^1}(x)=\tilde{u}_{y^1y^1}(y)-\tilde{u}_{y^1}(y),
\end{equation}
and for $2\leq i,j\leq d$,
\begin{equation} \label{eq11231907}
    u_{x^i}(x)=\tilde{u}_{y^i}(y), \quad x^1u_{x^1x^i}(x)=\tilde{u}_{y^1y^i}(y), \quad u_{x^ix^j}(x)=\tilde{u}_{y^iy^j}(y).
\end{equation}
Since $\Phi$ is a smooth diffeomorphism, these identities also hold for weak derivatives, and $u\in W_{1,\text{loc}}^k(\bR_+^d)$ if and only if $\tilde{u}\in W_{1,\text{loc}}^k(\bR^d)$ (see e.g. \cite[Theorem 3.41]{AF03}).
Moreover, since $dx^1=e^{y^1}dy^1$, for $p\in(1,\infty)$ and $\theta\in\bR$, we have
\begin{equation} \label{eq11232108}
    (x^1)^{\theta-1}dx=e^{\theta y^1}dy=\psi(y)^pdy,\qquad \psi(y):=e^{\theta y^1/p}.
\end{equation}
Note that $\psi$ satisfies both conditions in Assumption \ref{as_psi}.

\begin{lemma} \label{lem11240040}
Let $p\in(1,\infty)$, $\theta\in\bR$, and $\psi(y)=e^{\theta y^1/p}$.
Let $\tilde{w}$ be as in Definition \ref{def_half} with $[w_1]_{A_p(\bR)}\leq K_w$ and $[w_2]_{A_p(\bR^{d-1})}\leq K_w$, and denote $w:=\tilde{w}\circ\Phi$.

\begin{enumerate}[(i)]
\item For any measurable function $g$ on $\bR_+^d$,
\begin{equation*}
    \|g\|_{L_{p,\theta}(\bR_+^d,\tilde{w})}=\|\psi\tilde{g}\|_{L_p(\bR^d,w)}.
\end{equation*}

\item Let $u\in W_{1,\text{loc}}^1(\bR_+^d)$.
Then $u\in H_{p,\theta}^1(\bR_+^d,\tilde{w})$ if and only if $\tilde{u}\in W_{p,\psi}^1(\bR^d,w)$.
Moreover, for any $\lambda>0$,
\begin{align} \label{eq11240043}
    &\left\|\left(|x^{1}u_{x^{1}}|^{2}+\sum_{i=2}^{d}|u_{x^{i}}|^{2}\right)^{1/2}\right\|_{L_{p,\theta}(\bR_{+}^{d},\tilde{w})}+\sqrt{\lambda}\|u\|_{L_{p,\theta}(\bR_{+}^{d},\tilde{w})} \nonumber
    \\
    &=\|\psi\nabla_{y}\tilde{u}\|_{L_{p}(\bR^{d},w)}+\sqrt{\lambda}\|\psi\tilde{u}\|_{L_{p}(\bR^{d},w)}.
\end{align}

\item Let $u\in W_{1,\text{loc}}^2(\bR_+^d)$.
Then $u\in H_{p,\theta}^2(\bR_+^d,\tilde{w})$ if and only if $\tilde{u}\in W_{p,\psi}^2(\bR^d,w)$.
Moreover, for any $\lambda\geq1$,
\begin{align} \label{eq11240044}
    &\frac{1}{2}\left(\|\psi D_{y}^{2}\tilde{u}\|_{L_{p}(\bR^{d},w)}+\sqrt{\lambda}\|\psi\nabla_{y}\tilde{u}\|_{L_{p}(\bR^{d},w)}+\lambda\|\psi\tilde{u}\|_{L_{p}(\bR^{d},w)}\right) \nonumber
    \\
    &\leq \left\|\left(|(x^{1})^{2}u_{x^{1}x^{1}}|^{2}+2\sum_{i=2}^{d}|x^{1}u_{x^{1}x^{i}}|^{2}+\sum_{i,j=2}^{d}|u_{x^{i}x^{j}}|^{2}\right)^{1/2}\right\|_{L_{p,\theta}(\bR_{+}^{d},\tilde{w})} \nonumber
    \\
    &\quad+\sqrt{\lambda}\left\|\left(|x^{1}u_{x^{1}}|^{2}+\sum_{i=2}^{d}|u_{x^{i}}|^{2}\right)^{1/2}\right\|_{L_{p,\theta}(\bR_{+}^{d},\tilde{w})}+\lambda\|u\|_{L_{p,\theta}(\bR_{+}^{d},\tilde{w})} \nonumber
    \\
    &\leq 2\left(\|\psi D_{y}^{2}\tilde{u}\|_{L_{p}(\bR^{d},w)}+\sqrt{\lambda}\|\psi\nabla_{y}\tilde{u}\|_{L_{p}(\bR^{d},w)}+\lambda\|\psi\tilde{u}\|_{L_{p}(\bR^{d},w)}\right).
\end{align}

\item For $k\in\{1,2\}$, $H_{p,\theta}^k(\bR_+^d,\tilde{w})$ is a Banach space, and $C_c^\infty(\bR_+^d)$ is dense in $H_{p,\theta}^k(\bR_+^d,\tilde{w})$.
\end{enumerate}
\end{lemma}

\begin{proof}
$(i)$ Due to \eqref{eq11232108},
\begin{equation*}
    \|g\|_{L_{p,\theta}(\bR_+^d,\tilde{w})}^p=\int_{\bR^d}|\tilde{g}(y)|^pe^{\theta y^1}w(y)dy=\|\psi\tilde{g}\|_{L_p(\bR^d,w)}^p.
\end{equation*}

$(ii)$
Since the first assertion follows immediately from \eqref{eq11240043} by taking $\lambda=1$, it suffices to prove \eqref{eq11240043}.

By \eqref{eq11231906} and \eqref{eq11231907}, for $x=\Phi(y)$,
\begin{equation*}
    |x^1u_{x^1}(x)|^2+\sum_{i=2}^d|u_{x^i}(x)|^2=|\nabla_y\tilde{u}(y)|^2.
\end{equation*}
Thus, \eqref{eq11240043} follows from $(i)$.

$(iii)$
Since the first assertion follows immediately from \eqref{eq11240044} by taking $\lambda=1$, it suffices to prove \eqref{eq11240044}.

Denote
\begin{equation*}
    I:=\left\|\left(|(x^{1})^{2}u_{x^{1}x^{1}}|^{2}+2\sum_{i=2}^{d}|x^{1}u_{x^{1}x^{i}}|^{2}+\sum_{i,j=2}^{d}|u_{x^{i}x^{j}}|^{2}\right)^{1/2}\right\|_{L_{p,\theta}(\bR_{+}^{d},\tilde{w})}.
\end{equation*}
By \eqref{eq11231906}, \eqref{eq11231907}, and $(i)$, we have $I=\|\psi G\|_{L_p(\bR^d,w)}$, where
\begin{equation*}
    G:=\left(|\tilde{u}_{y^1y^1}-\tilde{u}_{y^1}|^{2}+2\sum_{i=2}^{d}|\tilde{u}_{y^1y^i}|^{2}+\sum_{i,j=2}^{d}|\tilde{u}_{y^iy^j}|^{2}\right)^{1/2}.
\end{equation*}
By the triangle inequality,
\begin{equation*}
    G\leq|D_y^2\tilde{u}|+|\tilde{u}_{y^1}|,\qquad |D_y^2\tilde{u}|\leq G+|\tilde{u}_{y^1}|.
\end{equation*}
Since $\lambda\geq1$,
\begin{align*}
    &I\leq\|\psi D_y^2\tilde{u}\|_{L_p(\bR^d,w)}+\sqrt{\lambda}\|\psi\nabla_y\tilde{u}\|_{L_p(\bR^d,w)},
    \\
    &\|\psi D_y^2\tilde{u}\|_{L_p(\bR^d,w)} \leq I+\sqrt{\lambda}\|\psi\nabla_y\tilde{u}\|_{L_p(\bR^d,w)}.
\end{align*}
Combining these with \eqref{eq11240043} multiplied by $\sqrt{\lambda}$, we obtain \eqref{eq11240044}.

$(iv)$ 
By $(ii)$ and $(iii)$, one can see that the map $u\mapsto\tilde{u}$ is an isomorphism from $H_{p,\theta}^{k}(\bR_{+}^{d},\tilde{w})$ onto $W_{p,\psi}^{k}(\bR^{d},w)$, and it maps $C_c^\infty(\bR_+^d)$ onto $C_c^\infty(\bR^d)$.
Therefore, the claim follows from Proposition \ref{prop11231952}.
The lemma is proved.
\end{proof}

\begin{remark}
We describe the behavior of functions in $H_{p,\theta}^k(\bR_+^d)$ near the boundary.
Let $p>d$, $\theta\in\bR$, and $u\in H_{p,\theta}^1(\bR_+^d)$.
By Lemmas \ref{lem11231408} and \ref{lem11240040}, we have $v:=\psi\tilde{u}\in W_p^1(\bR^d)$, where $\psi(y)=e^{\theta y^1/p}$.
Since $p>d$, by the Sobolev embedding theorem, $v$ is bounded and uniformly continuous on $\bR^d$.
This together with $v\in L_p(\bR^d)$ implies that $v(y)\to0$ as $|y|\to\infty$.
Since $u(x)=(x^1)^{-\theta/p}v(\ln x^1,x')$, we get
\begin{equation*}
    |u(x)|\leq C\|u\|_{H_{p,\theta}^1(\bR_+^d)}(x^1)^{-\theta/p},\quad x\in\bR_+^d,
\end{equation*}
where $C=C(d,p,\theta)$, and
\begin{equation*}
    \lim_{x^1\to0}\sup_{x'\in\bR^{d-1}}(x^1)^{\theta/p}|u(x^1,x')|=0.
\end{equation*}
In particular, if $\theta\leq0$, then $u(x^1,x')\to0$ as $x^1\to0$ uniformly in $x'$.
On the other hand, if $\theta>0$, then functions in $H_{p,\theta}^k(\bR_+^d)$ may have nonzero boundary values.
Indeed, let $\chi\in C^\infty([0,\infty))$ be such that $\chi=1$ on $[0,1]$ and $\chi=0$ on $[2,\infty)$, and let $\phi\in C_c^\infty(\bR^{d-1})$.
Then, since $\int_0^2r^{\theta-1}dr<\infty$, the function $u(x):=\chi(x^1)\phi(x')$ belongs to $H_{p,\theta}^2(\bR_+^d)$, and $u(x^1,x')\to\phi(x')$ as $x^1\to0$.
\end{remark}

\section{Proofs of the Main Theorems} \label{sec_proof}

\subsection{Proof of Theorem \ref{thm_main_whole}}

We first derive the transformed non-degenerate equations on $\bR^d$ satisfied by $v=\psi u$ in both non-divergence and divergence forms.

\begin{lemma} \label{lem11240105}
Suppose that Assumption \ref{as_ellip} holds, and let $v(x):=\psi(x)u(x)$.

\begin{enumerate}[(i)]
\item \emph{(Non-divergence form)} Under Assumption \ref{as_psi} $(ii)$, for any $u\in W_{1,\text{loc}}^2(\bR^d)$, we have a.e.\ in $\bR^d$:
\begin{equation} \label{eq11240105}
    \cL_\psi u(x)-\lambda\psi(x)u(x)=\tilde{\cL}v(x)-\lambda v(x):=a^{ij}(x)v_{x^i x^j}(x)+\tilde{b}^i(x)v_{x^i}(x)+(\tilde{c}(x)-\lambda)v(x),
\end{equation}
where
\begin{equation*}
    \tilde{b}^i(x):=b^i(x)-2a^{ij}(x)\frac{\psi_{x^j}(x)}{\psi(x)}
\end{equation*}
and
\begin{equation*}
    \tilde{c}(x):=c(x)-b^i(x)\frac{\psi_{x^i}(x)}{\psi(x)}+2a^{ij}(x)\frac{\psi_{x^i}(x)\psi_{x^j}(x)}{\psi(x)^2}-a^{ij}(x)\frac{\psi_{x^i x^j}(x)}{\psi(x)}.
\end{equation*}
Moreover, $\tilde{b}^i,\tilde{c}\in L_\infty(\bR^d)$ and
\begin{align} \label{eq11240108}
    \mathop{\text{ess\,sup}}_{x\in\bR^d}\sum_{i=1}^d|\tilde{b}^i(x)|&\leq M_0+2d\nu_2K_\psi, \nonumber
    \\
    \mathop{\text{ess\,sup}}_{x\in\bR^d}|\tilde{c}(x)|&\leq M_0(1+K_\psi)+2\nu_2K_\psi^2+d\nu_2K_\psi.
\end{align}

\item \emph{(Divergence form)} Under Assumption \ref{as_psi} $(i)$, a function $u\in W_{1,\text{loc}}^1(\bR^d)$ is a weak solution to \eqref{eq_div} if and only if $v=\psi u\in W_{1,\text{loc}}^1(\bR^d)$ is a weak solution to
\begin{align} \label{eq11240106}
    \tilde{\cL}^{\text{div}}v-\lambda v:=D_{x^i}\!\left(a^{ij}v_{x^j}+\tilde{b}_1^iv\right)+\tilde{b}_2^jv_{x^j}+(\tilde{c}_{\text{div}}-\lambda)v =D_{x^i}f_i+f_0,
\end{align}
where
\begin{equation*}
    \tilde{b}_1^i(x):=\hat{b}^i(x)-a^{ij}(x)\frac{\psi_{x^j}(x)}{\psi(x)},\qquad \tilde{b}_2^j(x):=b^j(x)
\end{equation*}
and
\begin{equation*}
    \tilde{c}_{\text{div}}(x):=c(x)-b^i(x)\frac{\psi_{x^i}(x)}{\psi(x)}.
\end{equation*}
Moreover, $\tilde{b}_1^i,\tilde{b}_2^j,\tilde{c}_{\text{div}}\in L_\infty(\bR^d)$ and
\begin{align} \label{eq11241329}
    \mathop{\text{ess\,sup}}_{x\in\bR^d}\sum_{i=1}^d\left(|\tilde{b}_1^i(x)|+|\tilde{b}_2^i(x)|\right)&\leq M_0+d\nu_2K_\psi, \nonumber
    \\
    \mathop{\text{ess\,sup}}_{x\in\bR^d}|\tilde{c}_{\text{div}}(x)|&\leq M_0(1+K_\psi).
\end{align}
\end{enumerate}
\end{lemma}

\begin{proof}
$(i)$ Multiplying \eqref{eq11231427} by $a^{ij}(x)$ and using the symmetry $a^{ij}(x)=a^{ji}(x)$, we have
\begin{equation*}
        a^{ij}\psi u_{x^i x^j}=a^{ij}v_{x^i x^j}-\frac{2a^{ij}\psi_{x^j}}{\psi}v_{x^i}+\left(\frac{2a^{ij}\psi_{x^i}\psi_{x^j}}{\psi^2}-\frac{a^{ij}\psi_{x^i x^j}}{\psi}\right)v.
\end{equation*}
Similarly, by \eqref{eq11231425},
\begin{equation*}
        \psi b^iu_{x^i}=b^iv_{x^i}-b^i\frac{\psi_{x^i}}{\psi}v,\qquad \psi(c-\lambda)u=(c-\lambda)v.
\end{equation*}
Thus, \eqref{eq11240105} follows by summing these identities.
Moreover, \eqref{eq11240108} easily follows from \eqref{eqbound}, \eqref{eq_ellip}, and \eqref{eq11181439}.

$(ii)$ By \eqref{eq11231425}, we obtain that
\begin{equation*}
        a^{ij}\psi u_{x^j}+\psi\hat{b}^iu=a^{ij}\left(v_{x^j}-\frac{\psi_{x^j}}{\psi}v\right)+\hat{b}^iv=a^{ij}v_{x^j}+\tilde{b}_1^iv
\end{equation*}
and
\begin{equation*}
        \psi b^iu_{x^i}+\psi(c-\lambda)u=b^i\left(v_{x^i}-\frac{\psi_{x^i}}{\psi}v\right)+(c-\lambda)v=\tilde{b}_2^iv_{x^i}+(\tilde{c}_{\text{div}}-\lambda)v.
\end{equation*}
Consequently, for every test function $\varphi\in C_c^\infty(\bR^d)$, the weak formulation \eqref{eq_weak} for $u$ is identical to the weak formulation of \eqref{eq11240106} for $v$. 
Moreover, as in \eqref{eq11240108}, \eqref{eq11241329} follows directly from \eqref{eqbound}, \eqref{eq_ellip}, and \eqref{eq11181438}.
The lemma is proved.
\end{proof}

We next consider equations without lower-order terms.
More precisely, we consider
\begin{equation} \label{eq11241335}
    \cL_0 v-\lambda v:=a^{ij}(x)v_{x^i x^j}(x)-\lambda v(x)=g(x) \quad\text{in }\bR^d
\end{equation}
and
\begin{equation} \label{eq11241336}
    \cL_0^{\text{div}}v-\lambda v:=D_{x^i}\!\left(a^{ij}(x)v_{x^j}(x)\right)-\lambda v(x)=D_{x^i}g_i(x)+g_0(x) \quad\text{in }\bR^d,
\end{equation}
which are \eqref{eq_nondiv} and \eqref{eq_div} with $\psi\equiv1$ and $b^i=\hat{b}^i=c=0$.
In the following proposition, we present the unique solvability of these equations.
The proof is provided in Appendix \ref{sec_class}.

\begin{proposition} \label{prop11262233}
Let $p\in(1,\infty)$, $K_w\geq1$, and $w\in A_p(\bR^d)$ with $[w]_{A_p(\bR^d)}\leq K_w$.
Suppose that Assumption \ref{as_ellip} holds.
Then there exist constants $\delta>0$, $\Lambda\geq1$, and $N_0>0$, depending only on $d,p,\nu_1,\nu_2$, and $K_w$, such that if Assumption \ref{as_smo} ($\delta$) holds for some $R_0>0$, then the following assertions hold for any $\lambda\geq\tilde{\lambda}_0:=\max\{1,\Lambda R_0^{-2}\}$.

\begin{enumerate}[(i)]
\item For any $g\in L_p(\bR^d,w)$, equation \eqref{eq11241335} has a unique strong solution $v\in W_p^2(\bR^d,w)$ satisfying
\begin{equation} \label{eq11262230}
    \|D^2v\|_{L_p(\bR^d,w)}+\sqrt{\lambda}\|\nabla v\|_{L_p(\bR^d,w)}+\lambda\|v\|_{L_p(\bR^d,w)}\leq N_0\|g\|_{L_p(\bR^d,w)}.
\end{equation}

\item For any $g_0,g_1,\dots,g_d\in L_p(\bR^d,w)$, equation \eqref{eq11241336} has a unique weak solution $v\in W_p^1(\bR^d,w)$ satisfying
\begin{equation} \label{eq11262231}
    \|\nabla v\|_{L_p(\bR^d,w)}+\sqrt{\lambda}\|v\|_{L_p(\bR^d,w)}\leq N_0\left(\sum_{i=1}^d\|g_i\|_{L_p(\bR^d,w)}+\frac{1}{\sqrt{\lambda}}\|g_0\|_{L_p(\bR^d,w)}\right).
\end{equation}
\end{enumerate}
\end{proposition}

\begin{remark} \label{rem11261353}
We show that the solutions in Theorem \ref{thm_main_whole} are independent of the weight $w$.
More precisely, if $w_1,w_2\in A_p(\bR^d)$ and the given data belong to both $L_p(\bR^d,w_1)$ and $L_p(\bR^d,w_2)$, then the solutions corresponding to $w_1$ and $w_2$ coincide.

To see this, let $K\geq1$ be a constant such that $[w_1]_{A_p(\bR^d)},[w_2]_{A_p(\bR^d)}\leq K$.
Since $(w_1+w_2)^{-1/(p-1)}\leq w_i^{-1/(p-1)}$ for $i=1,2$, we have $w_1+w_2\in A_p(\bR^d)$ and
\begin{equation*}
    [w_1+w_2]_{A_p(\bR^d)}\leq[w_1]_{A_p(\bR^d)}+[w_2]_{A_p(\bR^d)}\leq2K.
\end{equation*}
Thus, if we take $\delta$ and $\lambda_0$ in Theorem \ref{thm_main_whole} with $K_w=2K$, then the theorem is applicable to each of the weights $w_1$, $w_2$, and $w_1+w_2$.
Let $\lambda>\lambda_0$ and $f\in L_p(\bR^d,w_1)\cap L_p(\bR^d,w_2)$, and for $i=1,2$, let $u_i\in W_{p,\psi}^2(\bR^d,w_i)$ be the strong solution to \eqref{eq_nondiv}.
Since $f\in L_p(\bR^d,w_1+w_2)$, there is also a strong solution $u\in W_{p,\psi}^2(\bR^d,w_1+w_2)$ to \eqref{eq_nondiv}.
Note that $u\in W_{p,\psi}^2(\bR^d,w_i)$ due to $w_i\leq w_1+w_2$.
Hence, by the uniqueness result in $W_{p,\psi}^2(\bR^d,w_i)$, we get $u=u_i$ for $i=1,2$, and thus $u_1=u_2$.
The divergence case can also be proved in the same way.
\end{remark}

\begin{proof}[Proof of Theorem \ref{thm_main_whole}]
Let $\delta$, $\tilde{\lambda}_0$, and $N_0$ be the constants in Proposition \ref{prop11262233}, and suppose that Assumption \ref{as_smo} ($\delta$) holds for some $R_0>0$.

$(i)$ Let $v:=\psi u$.
By Lemma \ref{lem11231408} $(ii)$ and Lemma \ref{lem11240105} $(i)$, $u\in W_{p,\psi}^2(\bR^d,w)$ is a strong solution to \eqref{eq_nondiv} if and only if $v\in W_p^2(\bR^d,w)$ is a strong solution to
\begin{equation} \label{eq11261621}
    \tilde{\cL}v-\lambda v=f \quad\text{in }\bR^d,
\end{equation}
where $\tilde{\cL}$ is the operator in \eqref{eq11240105}.
Moreover, by \eqref{eq11231438}, if $\lambda\geq1$ and
\begin{equation} \label{eq11262235}
    \|D^2v\|_{L_p(\bR^d,w)}+\sqrt{\lambda}\|\nabla v\|_{L_p(\bR^d,w)}+\lambda\|v\|_{L_p(\bR^d,w)}\leq2N_0\|f\|_{L_p(\bR^d,w)},
\end{equation}
then \eqref{est_nondiv} holds with $C=2C_2N_0$.
Thus, by Proposition \ref{prop11262233} $(i)$ and the method of continuity, it suffices to find $\lambda_0\geq1$ such that \eqref{eq11262235} holds for any $\lambda>\lambda_0$ and $v\in W_p^2(\bR^d,w)$ satisfying \eqref{eq11261621}.

By \eqref{eq11240108}, there exists a constant $M_1=M_1(d,\nu_2,M_0,K_\psi)>0$ such that $\sum_{i=1}^d|\tilde{b}^i|+|\tilde{c}|\leq M_1$ a.e.\ in $\bR^d$.
Let $\lambda_0:=\max\{\tilde{\lambda}_0,(2N_0M_1)^2\}$ and $\lambda>\lambda_0$.
If $v\in W_p^2(\bR^d,w)$ satisfies \eqref{eq11261621}, then $v$ satisfies \eqref{eq11241335} with $g:=f-\tilde{b}^iv_{x^i}-\tilde{c}v$.
Thus, by \eqref{eq11262230} and $\lambda\geq1$,
\begin{align*}
    &\|D^2v\|_{L_p(\bR^d,w)}+\sqrt{\lambda}\|\nabla v\|_{L_p(\bR^d,w)}+\lambda\|v\|_{L_p(\bR^d,w)}
    \\
    &\leq N_0\|f\|_{L_p(\bR^d,w)}+N_0M_1\left(\|\nabla v\|_{L_p(\bR^d,w)}+\|v\|_{L_p(\bR^d,w)}\right)
    \\
    &\leq N_0\|f\|_{L_p(\bR^d,w)}+\frac{N_0M_1}{\sqrt{\lambda}}\left(\sqrt{\lambda}\|\nabla v\|_{L_p(\bR^d,w)}+\lambda\|v\|_{L_p(\bR^d,w)}\right).
\end{align*}
Since $N_0M_1/\sqrt{\lambda}\leq1/2$, we get \eqref{eq11262235}.

$(ii)$ Let $v:=\psi u$.
By Lemma \ref{lem11231408} $(i)$ and Lemma \ref{lem11240105} $(ii)$, $u\in W_{p,\psi}^1(\bR^d,w)$ is a weak solution to \eqref{eq_div} if and only if $v\in W_p^1(\bR^d,w)$ is a weak solution to \eqref{eq11240106}.
Moreover, by \eqref{eq11231437}, if $\lambda\geq1$ and
\begin{equation} \label{eq11261623}
    \|\nabla v\|_{L_p(\bR^d,w)}+\sqrt{\lambda}\|v\|_{L_p(\bR^d,w)}\leq2N_0\left(\sum_{i=1}^d\|f_i\|_{L_p(\bR^d,w)}+\frac{1}{\sqrt{\lambda}}\|f_0\|_{L_p(\bR^d,w)}\right),
\end{equation}
then \eqref{est_div} holds with $C=2C_2N_0$.
Thus, by Proposition \ref{prop11262233} $(ii)$ and the method of continuity, it suffices to find $\lambda_0\geq1$ such that \eqref{eq11261623} holds for any $\lambda>\lambda_0$ and weak solution $v\in W_p^1(\bR^d,w)$ to \eqref{eq11240106}.

By \eqref{eq11241329}, there exists a constant $M_1=M_1(d,\nu_2,M_0,K_\psi)>0$ such that $\sum_{i=1}^d(|\tilde{b}_1^i|+|\tilde{b}_2^i|)+|\tilde{c}_{\text{div}}|\leq M_1$ a.e.\ in $\bR^d$.
Set $\lambda_0:=\max\{\tilde{\lambda}_0,(4N_0M_1)^2\}$, and let $\lambda>\lambda_0$.
If $v\in W_p^1(\bR^d,w)$ is a weak solution to \eqref{eq11240106}, then $v$ is a weak solution to \eqref{eq11241336} with
\begin{equation*}
    g_i:=f_i-\tilde{b}_1^iv,\quad i=1,\dots,d,\qquad g_0:=f_0-\tilde{b}_2^jv_{x^j}-\tilde{c}_{\text{div}}v.
\end{equation*}
Thus, by \eqref{eq11262231} and $\lambda\geq1$,
\begin{align*}
    &\|\nabla v\|_{L_p(\bR^d,w)}+\sqrt{\lambda}\|v\|_{L_p(\bR^d,w)}
    \\
    &\leq N_0\left(\sum_{i=1}^d\|f_i\|_{L_p(\bR^d,w)}+\frac{1}{\sqrt{\lambda}}\|f_0\|_{L_p(\bR^d,w)}\right)
    \\
    &\quad+N_0M_1\|v\|_{L_p(\bR^d,w)}+\frac{N_0M_1}{\sqrt{\lambda}}\left(\|\nabla v\|_{L_p(\bR^d,w)}+\|v\|_{L_p(\bR^d,w)}\right)
    \\
    &\leq N_0\left(\sum_{i=1}^d\|f_i\|_{L_p(\bR^d,w)}+\frac{1}{\sqrt{\lambda}}\|f_0\|_{L_p(\bR^d,w)}\right)
    \\
    &\quad+\frac{2N_0M_1}{\sqrt{\lambda}}\left(\|\nabla v\|_{L_p(\bR^d,w)}+\sqrt{\lambda}\|v\|_{L_p(\bR^d,w)}\right).
\end{align*}
Since $2N_0M_1/\sqrt{\lambda}\leq1/2$, we get \eqref{eq11261623}.
The theorem is proved.
\end{proof}

\subsection{Proof of Theorem \ref{thm_main_half}}

Recall that 
\begin{equation*}
    \Phi(y):=(e^{y^1},y'),\qquad \Phi^{-1}(x)=(\ln x^1,x').
\end{equation*}

\begin{proof}[Proof of Theorem \ref{thm_main_half}]
Let $\gamma:=\theta/p$, $\psi(y):=e^{\gamma y^1}$, and $w:=\tilde{w}\circ\Phi$.
Then $\psi$ satisfies both conditions in Assumption \ref{as_psi} with $K_\psi=|\gamma|+\gamma^2$.
Moreover, since $w$ is a product of $A_p$ weights, we have $w\in A_p(\bR^d)$ and $[w]_{A_p(\bR^d)}\leq NK_w^2$, where $N=N(d,p)$.
Let $\delta$ be the constant in Theorem \ref{thm_main_whole} with $NK_w^2$ in place of $K_w$, and suppose that Assumption \ref{as_smo_half} ($\delta$) holds for some $R_0>0$.
As in Section \ref{sec_func}, for a function $h$ on $\bR_+^d$, we denote $\tilde{h}:=h\circ\Phi$.

$(i)$ By \eqref{eq11231906} and \eqref{eq11231907}, $u$ satisfies \eqref{eq_half_nondiv} a.e.\ in $\bR_+^d$ if and only if $\tilde{u}=u\circ\Phi$ satisfies
\begin{equation} \label{eq11262300}
    \psi a^{ij}\tilde{u}_{y^iy^j}+\psi b^i\tilde{u}_{y^i}+\psi(c-\lambda)\tilde{u}=f
\end{equation}
a.e.\ in $\bR^d$, where
\begin{equation*}
    b^i:=\bar{b}^i\circ\Phi-\delta_{i1}a^{11},\qquad c:=\bar{c}\circ\Phi,\qquad f:=\psi\tilde{g}.
\end{equation*}
This is \eqref{eq_nondiv} for $\tilde{u}$, and \eqref{eqbound} holds with $M_0=\bar{M}_0+\nu_2$.
In addition, by Lemma \ref{lem11240040} $(i)$ and $(iii)$, we have $\|f\|_{L_p(\bR^d,w)}=\|g\|_{L_{p,\theta}(\bR_+^d,\tilde{w})}$, and $u\in H_{p,\theta}^2(\bR_+^d,\tilde{w})$ if and only if $\tilde{u}\in W_{p,\psi}^2(\bR^d,w)$.
Therefore, by Theorem \ref{thm_main_whole} $(i)$, there exists $\lambda_0\geq1$ such that for any $\lambda>\lambda_0$, equation \eqref{eq11262300} has a unique strong solution $\tilde{u}\in W_{p,\psi}^2(\bR^d,w)$, and \eqref{est_nondiv} holds for $\tilde{u}$.
This implies that \eqref{eq_half_nondiv} has a unique strong solution $u\in H_{p,\theta}^2(\bR_+^d,\tilde{w})$, and \eqref{est_half_nondiv} follows from \eqref{eq11240044}.

$(ii)$ For $\eta\in C_c^\infty(\bR^d)$, let
\begin{equation*}
    \varphi(x):=(x^1)^{\gamma-1}\eta(\ln x^1,x'),\quad x\in\bR_+^d.
\end{equation*}
Then the map $\eta\mapsto\varphi$ is a bijection from $C_c^\infty(\bR^d)$ onto $C_c^\infty(\bR_+^d)$, and for $x=\Phi(y)$,
\begin{equation*}
    \varphi dx=\psi\eta dy,\qquad x^1\varphi_{x^1}dx=\psi\left(\eta_{y^1}+(\gamma-1)\eta\right)dy,\qquad \varphi_{x^i}dx=\psi\eta_{y^i}dy,\quad i\geq2.
\end{equation*}
Thus, by \eqref{eq11231906}, \eqref{eq11231907}, and the change of variables $x=\Phi(y)$, $u$ satisfies \eqref{eq_half_weak} for any $\varphi\in C_c^\infty(\bR_+^d)$ if and only if $\tilde{u}$ satisfies
\begin{align*}
    &\int_{\bR^d}\psi\left(a^{ij}\tilde{u}_{y^j}+(\hat{b}^i\circ\Phi)\tilde{u}\right)\left(\eta_{y^i}+(\gamma-1)\delta_{i1}\eta\right)dy-\int_{\bR^d}\psi\left((\bar{b}^i\circ\Phi)\tilde{u}_{y^i}+(\bar{c}\circ\Phi-\lambda)\tilde{u}\right)\eta dy
    \\
    &=\int_{\bR^d}\psi\tilde{g}_i\left(\eta_{y^i}+(\gamma-1)\delta_{i1}\eta\right)dy-\int_{\bR^d}\psi\tilde{g}_0\eta dy
\end{align*}
for any $\eta\in C_c^\infty(\bR^d)$.
Here, we see that this is the weak formulation \eqref{eq_weak} of \eqref{eq_div} for $\tilde{u}$ with the lower-order coefficients
\begin{equation*}
    \hat{b}^i\circ\Phi,\qquad \bar{b}^i\circ\Phi+(1-\gamma)a^{1i},\qquad \bar{c}\circ\Phi+(1-\gamma)\hat{b}^1\circ\Phi
\end{equation*}
in place of $\hat{b}^i$, $b^i$, and $c$, respectively, and with
\begin{equation*}
    f_i:=\psi\tilde{g}_i,\quad i=1,\dots,d,\qquad f_0:=\psi\left(\tilde{g}_0+(1-\gamma)\tilde{g}_1\right).
\end{equation*}
For these coefficients, \eqref{eqbound} holds with a constant $M_0=M_0(d,p,\theta,\nu_2,\bar{M}_0)$.
In addition, by Lemma \ref{lem11240040} $(i)$ and $(ii)$,
\begin{equation*}
    \|f_i\|_{L_p(\bR^d,w)}=\|g_i\|_{L_{p,\theta}(\bR_+^d,\tilde{w})},\qquad \|f_0\|_{L_p(\bR^d,w)}\leq\|g_0\|_{L_{p,\theta}(\bR_+^d,\tilde{w})}+|1-\gamma|\|g_1\|_{L_{p,\theta}(\bR_+^d,\tilde{w})},
\end{equation*}
and $u\in H_{p,\theta}^1(\bR_+^d,\tilde{w})$ if and only if $\tilde{u}\in W_{p,\psi}^1(\bR^d,w)$.
Therefore, by Theorem \ref{thm_main_whole} $(ii)$, there exists $\lambda_0\geq1$ such that for any $\lambda>\lambda_0$, equation \eqref{eq_div} with the above coefficients and $f_0,f_1,\dots,f_d$ has a unique weak solution $\tilde{u}\in W_{p,\psi}^1(\bR^d,w)$, and \eqref{est_div} holds for $\tilde{u}$.
This implies that \eqref{eq_half_div} has a unique weak solution $u\in H_{p,\theta}^1(\bR_+^d,\tilde{w})$, and \eqref{est_half_div} follows from \eqref{eq11240043} and $\lambda\geq1$.
The theorem is proved.
\end{proof}

\appendix

\section{Proof of Proposition \ref{prop11262233}} \label{sec_class}

In this appendix, we aim to prove Proposition \ref{prop11262233}.
Throughout the appendix, we fix $p\in(1,\infty)$, $K_w\geq1$, and $w\in A_p(\bR^d)$ with $[w]_{A_p(\bR^d)}\leq K_w$, and we suppose that $A=(a^{ij})_{i,j=1}^d$ satisfies Assumption \ref{as_ellip}.
Without loss of generality, we assume that $\nu_1\leq1\leq\nu_2$.
We write $\|h\|_{p,w}:=\|h\|_{L_p(\bR^d,w)}$, and we use the operators in \eqref{eq11241335} and \eqref{eq11241336}, that is,
\begin{equation*}
    \cL_0u=a^{ij}u_{x^ix^j},\qquad \cL_0^{\text{div}}u=D_{x^i}(a^{ij}u_{x^j}).
\end{equation*}
Recall that $a^{ij}=a^{ji}$ is assumed for $\cL_0$.
We first prove a priori estimates for these operators in Theorems \ref{thm11271115} and \ref{thm11271141}, and then we complete the proof by the method of continuity.

\subsection{Preliminaries}

We first recall the notation introduced before Assumption \ref{as_smo}.
For $x_0\in\bR^d$, $r>0$, and $\cR\in O(d)$, we write $y=(y^1,y')=\cR(x-x_0)$, and the cylinder $C_r(x_0)$ and the partial average $\bar{A}_{x_0,r}$ of $A$ are given by
\begin{equation*}
    C_r(x_0)=\{x\in\bR^d:|y^1|<r,\,|y'|<r\},\qquad \bar{A}_{x_0,r}(y^1)=\aint_{|y'|<r}A(x_0+\cR^{-1}(y^1,y'))dy'.
\end{equation*}
Note that $\bar{A}_{x_0,r}$ depends only on the one variable $y^1$.
Moreover, since $\bar{A}_{x_0,r}(y^1)$ is an average of $A$, it satisfies \eqref{eq_ellip}, and it is symmetric if $A$ is symmetric.

We also use the following change of coordinates.
Let $x_0\in\bR^d$ and $\cR\in O(d)$, and for a function $u$ on $\bR^d$, let
\begin{equation*}
    v(y):=u(x_0+\cR^{-1}y),\qquad \tilde{A}(y)=(\tilde{a}^{ij}(y))_{i,j=1}^d:=\cR A(x_0+\cR^{-1}y)\cR^{-1}.
\end{equation*}
Then for $x=x_0+\cR^{-1}y$, we have $|\nabla u(x)|=|\nabla v(y)|$, $|D^2u(x)|=|D^2v(y)|$, and
\begin{equation} \label{eq11261332}
    a^{ij}(x)u_{x^ix^j}(x)=\tilde{a}^{ij}(y)v_{y^iy^j}(y),\qquad D_{x^i}(a^{ij}u_{x^j})(x)=D_{y^i}(\tilde{a}^{ij}v_{y^j})(y).
\end{equation}

In the following lemma, we extend $A$ and $w$ to $\bR^{d+1}$ and show that the conditions on them are preserved.

\begin{lemma} \label{lem11261331}
Suppose that Assumption \ref{as_smo} ($\gamma$) holds, and for $(x,s)\in\bR^d\times\bR$, let
\begin{equation*}
    \tilde{A}(x,s):=\text{diag}(A(x),1),\qquad \tilde{w}(x,s):=w(x),
\end{equation*}
where $\text{diag}(A(x),1)$ is the $(d+1)\times(d+1)$ block diagonal matrix with the blocks $A(x)$ and $1$.
Then $\tilde{A}$ satisfies \eqref{eq_ellip} and Assumption \ref{as_smo} ($N\gamma$) on $\bR^{d+1}$ with the same $R_0$.
Moreover, $\tilde{w}\in A_p(\bR^{d+1})$ and $[\tilde{w}]_{A_p(\bR^{d+1})}\leq NK_w$ with $N=N(d,p)$.
\end{lemma}

\begin{proof}
Since $\tilde{A}$ is block diagonal and $\nu_1\leq1\leq\nu_2$, it easily follows that $\tilde{A}$ satisfies \eqref{eq_ellip} on $\bR^{d+1}$.
Let $(x_0,s_0)\in\bR^d\times\bR$ and $r\in(0,R_0]$, and let $\cR=\cR(x_0,r)$ be the orthogonal matrix in Assumption \ref{as_smo} ($\gamma$).
For $\tilde{A}$, we take the orthogonal matrix $\text{diag}(\cR,1)\in O(d+1)$.
Then the corresponding coordinates are $(y,\sigma)=(\cR(x-x_0),s-s_0)$, and the cylinder and the partial average of $\tilde{A}$ are
\begin{equation*}
    \tilde{C}:=\{(x,s):|y^1|<r,\,|(y',\sigma)|<r\} \quad\text{and}\quad \text{diag}(m(y^1),1),
\end{equation*}
respectively, where
\begin{equation*}
    m(y^1):=\aint_{|(y',\sigma)|<r}A(x_0+\cR^{-1}(y^1,y'))dy'd\sigma.
\end{equation*}
Since $\tilde{C}\subset C_r(x_0)\times(s_0-r,s_0+r)$ and $|C_r(x_0)\times(s_0-r,s_0+r)|=N(d)|\tilde{C}|$, by \eqref{eq_smo},
\begin{equation} \label{eq11261333}
    \aint_{\tilde{C}}\left|A(x)-\bar{A}_{x_0,r}(y^1)\right|dxds\leq N\aint_{C_r(x_0)}\left|A(x)-\bar{A}_{x_0,r}(y^1)\right|dx\leq N\gamma.
\end{equation}
On the other hand, since $m(y^1)$ is an average of $A(x_0+\cR^{-1}(y^1,y'))$ over $|(y',\sigma)|<r$,
\begin{equation*}
    \left|\bar{A}_{x_0,r}(y^1)-m(y^1)\right|\leq\aint_{|(y',\sigma)|<r}\left|A(x_0+\cR^{-1}(y^1,y'))-\bar{A}_{x_0,r}(y^1)\right|dy'd\sigma.
\end{equation*}
By taking the average over $|y^1|<r$, we get
\begin{equation*}
    \aint_{\tilde{C}}\left|\bar{A}_{x_0,r}(y^1)-m(y^1)\right|dxds\leq\aint_{\tilde{C}}\left|A(x)-\bar{A}_{x_0,r}(y^1)\right|dxds.
\end{equation*}
Therefore, by the triangle inequality and \eqref{eq11261333},
\begin{align*}
    \aint_{\tilde{C}}\left|\tilde{A}(x,s)-\text{diag}(m(y^1),1)\right|dxds&=\aint_{\tilde{C}}\left|A(x)-m(y^1)\right|dxds
    \\
    &\leq2\aint_{\tilde{C}}\left|A(x)-\bar{A}_{x_0,r}(y^1)\right|dxds\leq N\gamma.
\end{align*}
Thus, $\tilde{A}$ satisfies Assumption \ref{as_smo} ($N\gamma$) on $\bR^{d+1}$ with the same $R_0$.

Similarly, for any ball $\tilde{B}\subset\bR^{d+1}$ of radius $r>0$ centered at $(x_0,s_0)$ and any nonnegative measurable function $h$ on $\bR^d$,
\begin{equation*}
    \aint_{\tilde{B}}h(x)dxds\leq N\aint_{B_r(x_0)}h(x)dx.
\end{equation*}
Applying this to $h=w$ and $h=w^{-1/(p-1)}$, we get $[\tilde{w}]_{A_p(\bR^{d+1})}\leq NK_w$.
The lemma is proved.
\end{proof}

We next recall a version of the Fefferman-Stein theorem on sharp functions.
By open dyadic cubes, we mean the cubes $2^{-n}(k+(0,1)^d)$ with $n\in\bZ$ and $k\in\bZ^d$.

\begin{lemma} \label{lem11271109}
Let $N_1\geq1$, and let $U,G\in L_p(\bR^d,w)$ be nonnegative functions.
Suppose that for every open dyadic cube $Q$, there exists a nonnegative measurable function $U_Q$ on $Q$ such that $N_1^{-1}U\leq U_Q\leq N_1U$ a.e.\ on $Q$ and
\begin{equation*}
    \aint_Q|U_Q-(U_Q)_Q|dx\leq G(z)
\end{equation*}
for all $z\in Q$.
Then $\|U\|_{p,w}\leq N\|G\|_{p,w}$, where $N=N(d,p,K_w,N_1)$.
\end{lemma}

\begin{proof}
By \cite[Theorem 2.4 $(ii)$]{DK18} with $f=U$, $f^Q=N_1U_Q$, $v=N_1^2U$, and $g=N_1G$, there exists $\beta=\beta(d,p,K_w)>0$ such that
\begin{equation*}
    \|U\|_{p,w}^p\leq N\|G\|_{p,w}^{\beta}\|U\|_{p,w}^{p-\beta}.
\end{equation*}
Since $\|U\|_{p,w}<\infty$, we get the desired estimate.
The lemma is proved.
\end{proof}

\subsection{Non-divergence form equations}

We first present a mean oscillation estimate for operators whose coefficients depend only on $x^1$.

\begin{lemma} \label{lem11271024}
Let $q\in(1,\infty)$ and $\bar{A}=(\bar{a}^{ij})_{i,j=1}^d:\bR\to\bR^{d\times d}$ be a symmetric measurable function satisfying \eqref{eq_ellip}.
Then there exist constants $\alpha\in(0,1]$ and $N>0$, depending only on $d,q,\nu_1$, and $\nu_2$, such that for any $\kappa\geq4$, $r>0$, $x_0\in\bR^d$, and $v\in C_c^\infty(\bR^d)$,
\begin{align} \label{eq11271038}
    &\sum_{(i,j)\neq(1,1)}\aint_{B_r(x_0)}\left|v_{x^ix^j}-(v_{x^ix^j})_{B_r(x_0)}\right|dx \nonumber
    \\
    &\leq N\kappa^{-\alpha}\left(\aint_{B_{\kappa r}(x_0)}|D^2v|^qdx\right)^{1/q}+N\kappa^{(d+2)/q}\left(\aint_{B_{\kappa r}(x_0)}|\bar{a}^{ij}(x^1)v_{x^ix^j}|^qdx\right)^{1/q}.
\end{align}
\end{lemma}

\begin{proof}
This is a consequence of the corresponding estimate for parabolic equations in \cite[Proposition 3.11]{D11}.
Indeed, take $\eta\in C_c^\infty(\bR)$ such that $\eta=1$ on $[-(\kappa r)^2,0]$, and denote $Q_\rho:=(-\rho^2,0)\times B_\rho(x_0)$ for $\rho>0$.
We apply \cite[Proposition 3.11]{D11} to $u(t,x):=\eta(t)v(x)$ on the parabolic cylinders $Q_r$ and $Q_{\kappa r}$.
Then we obtain
\begin{align*}
    &\sum_{(i,j)\neq(1,1)}\aint_{Q_r}\left|u_{x^ix^j}-(u_{x^ix^j})_{Q_r}\right|^qdxdt
    \\
    &\leq N\kappa^{-\alpha q}\aint_{Q_{\kappa r}}\left(|u_t|^q+|D^2u|^q\right)dxdt+N\kappa^{d+2}\aint_{Q_{\kappa r}}\left|-u_t+\bar{a}^{ij}(x^1)u_{x^ix^j}\right|^qdxdt,
\end{align*}
where $(u_{x^ix^j})_{Q_r}$ is the average of $u_{x^ix^j}$ over $Q_r$, and the constants $\alpha\in(0,1]$ and $N>0$ depend only on $d,q,\nu_1$, and $\nu_2$.
Since $u_t=0$ and $u=v$ on $Q_{\kappa r}$, the averages over $Q_r$ and $Q_{\kappa r}$ are equal to the averages over $B_r(x_0)$ and $B_{\kappa r}(x_0)$, respectively.
Thus, we get \eqref{eq11271038} by H\"older's inequality.
The lemma is proved.
\end{proof}

\begin{lemma} \label{lem11271045}
There exist constants $\gamma_1>0$ and $N>0$, depending only on $d,p,\nu_1,\nu_2$, and $K_w$, such that under Assumption \ref{as_smo} ($\gamma_1$), we have
\begin{equation*}
    \|D^2u\|_{p,w}\leq N\|\cL_0u\|_{p,w}
\end{equation*}
for any $x_0\in\bR^d$ and $u\in C_c^\infty(B_{R_0}(x_0))$.
\end{lemma}

\begin{proof}
Let $x_0\in\bR^d$ and $u\in C_c^\infty(B_{R_0}(x_0))$, and denote $f:=\cL_0u$ and $U:=|D^2u|$.
By the reverse H\"older inequality for $A_p$ weights, there exists $p_0=p_0(d,p,K_w)\in(1,p)$ such that $w\in A_{p_0}(\bR^d)$ and $[w]_{A_{p_0}(\bR^d)}\leq N(d,p,K_w)$ (see e.g. \cite[Corollary 7.2.6]{G14}).
Let
\begin{equation*}
    q=\mu:=(p/p_0)^{1/2}, \quad \nu:=\mu/(\mu-1).
\end{equation*}
Then we have $w\in A_{p/(q\mu)}(\bR^d)\subset A_{p/q}(\bR^d)$.
Let $\alpha$ be the constant in Lemma \ref{lem11271024} with this $q$, and let $\kappa\geq4$ and $\gamma_1>0$ be constants to be chosen later.

Let $Q$ be an open dyadic cube, and let $B_r(x_Q)$ be the smallest ball containing $Q$ with the same center.
Note that $|B_r(x_Q)|=N(d)|Q|$.
We let $(\hat{x},\rho):=(x_Q,\kappa r)$ if $\kappa r\leq R_0$, and $(\hat{x},\rho):=(x_0,R_0)$ otherwise.
Let $\cR=\cR(\hat{x},\rho)$ be the orthogonal matrix in Assumption \ref{as_smo} ($\gamma_1$), and in what follows, let $x$ and $y$ be related by $y=\cR(x-\hat{x})$.
Since $B_{\kappa r}(x_Q)\cap B_{R_0}(x_0)\subset B_\rho(\hat{x})\subset C_\rho(\hat{x})$ and $|C_\rho(\hat{x})|\leq N(d)|B_{\kappa r}(x_Q)|$, by \eqref{eq_smo},
\begin{equation} \label{app:error}
    \int_{B_{\kappa r}(x_Q)\cap B_{R_0}(x_0)}\left|A(x)-\bar{A}_{\hat{x},\rho}(y^1)\right|dx\leq\int_{C_\rho(\hat{x})}\left|A(x)-\bar{A}_{\hat{x},\rho}(y^1)\right|dx\leq N\gamma_1|B_{\kappa r}(x_Q)|.
\end{equation}
Let
\begin{equation*}
    v(y):=u(\hat{x}+\cR^{-1}y),\quad \bar{A}(y^1)=(\bar{a}^{ij}(y^1))_{i,j=1}^d:=\cR\bar{A}_{\hat{x},\rho}(y^1)\cR^{-1},
\end{equation*}
and let $\tilde{A}=(\tilde{a}^{ij})_{i,j=1}^d$ be the matrix in \eqref{eq11261332} with $\hat{x}$ in place of $x_0$.
Then $\bar{A}$ depends only on $y^1$, and it is symmetric and satisfies \eqref{eq_ellip}.
Moreover, by \eqref{eq11261332}, we have $\tilde{a}^{ij}(y)v_{y^iy^j}(y)=f(x)$.
Thus, using $|\tilde{A}(y)-\bar{A}(y^1)|=|A(x)-\bar{A}_{\hat{x},\rho}(y^1)|$, we get
\begin{equation*}
    \left|\bar{a}^{ij}(y^1)v_{y^iy^j}(y)-f(x)\right|\leq\left|A(x)-\bar{A}_{\hat{x},\rho}(y^1)\right| U(x).
\end{equation*}
Since $|A(x)-\bar{A}_{\hat{x},\rho}(y^1)|\leq N(d,\nu_2)$ and $U=0$ outside $B_{R_0}(x_0)$, by H\"older's inequality and \eqref{app:error},
\begin{equation} \label{app:nd-perturbation}
    \left(\aint_{B_{\kappa r}(x_Q)}\left|\bar{a}^{ij}(y^1)v_{y^iy^j}(y)-f(x)\right|^qdx\right)^{1/q}\leq N\gamma_1^{\frac{1}{q\nu}}\left(\aint_{B_{\kappa r}(x_Q)}U^{q\mu}dx\right)^{\frac{1}{q\mu}}.
\end{equation}
Denote $h_{ij}(x):=v_{y^iy^j}(y)$.
Then by Lemma \ref{lem11271024} applied to $v$ and $\bar{A}$, and by \eqref{app:nd-perturbation},
\begin{align} \label{eq11261334}
    &\sum_{(i,j)\neq(1,1)}\aint_{B_r(x_Q)}\left|h_{ij}-(h_{ij})_{B_r(x_Q)}\right|dx \nonumber
    \\
    &\leq N\kappa^{-\alpha}\left(\aint_{B_{\kappa r}(x_Q)}U^qdx\right)^{1/q}+N\kappa^{\frac{d+2}{q}}\left(\aint_{B_{\kappa r}(x_Q)}|f|^qdx\right)^{1/q} \nonumber
    \\
    &\quad+N\kappa^{\frac{d+2}{q}}\gamma_1^{\frac{1}{q\nu}}\left(\aint_{B_{\kappa r}(x_Q)}U^{q\mu}dx\right)^{\frac{1}{q\mu}}.
\end{align}

Now we define
\begin{equation*}
    U_Q:=\sum_{(i,j)\neq(1,1)}|h_{ij}|+|f| \quad\text{on } Q.
\end{equation*}
Since $\tilde{a}^{ij}(y)v_{y^iy^j}(y)=f(x)$ and $\tilde{a}^{11}\geq\nu_1$, we have $|h_{11}|\leq NU_Q$, and thus $N^{-1}U\leq U_Q\leq NU$ a.e.\ on $Q$, where $N=N(d,\nu_1,\nu_2)$.
Moreover, since $Q\subset B_r(x_Q)$ and $|B_r(x_Q)|=N(d)|Q|$,
\begin{equation*}
    \aint_Q|U_Q-(U_Q)_Q|dx\leq N\sum_{(i,j)\neq(1,1)}\aint_{B_r(x_Q)}\left|h_{ij}-(h_{ij})_{B_r(x_Q)}\right|dx+N\aint_{B_r(x_Q)}|f|dx.
\end{equation*}
Therefore, by \eqref{eq11261334}, for any $z\in Q$,
\begin{equation*}
    \aint_Q|U_Q-(U_Q)_Q|dx\leq G(z),
\end{equation*}
where
\begin{equation*}
    G:=N\kappa^{\frac{d+2}{q}}\bM_qf+N\kappa^{-\alpha}\bM_qU+N\kappa^{\frac{d+2}{q}}\gamma_1^{\frac{1}{q\nu}}\bM_{q\mu}U.
\end{equation*}
Here, $\bM_sh:=\left(\bM(|h|^s)\right)^{1/s}$ for $s\geq1$, and $\bM$ is the Hardy-Littlewood maximal operator introduced in the proof of Proposition \ref{prop11231952}.
Since $w\in A_{p/(q\mu)}(\bR^d)\subset A_{p/q}(\bR^d)$, by the weighted maximal function theorem (see \cite[Theorem 2.2]{DK18}), the operators $\bM_q$ and $\bM_{q\mu}$ are bounded on $L_p(\bR^d,w)$.
Thus, by Lemma \ref{lem11271109},
\begin{equation*}
    \|U\|_{p,w}\leq N\kappa^{\frac{d+2}{q}}\|f\|_{p,w}+N\left(\kappa^{-\alpha}+\kappa^{\frac{d+2}{q}}\gamma_1^{\frac{1}{q\nu}}\right)\|U\|_{p,w},
\end{equation*}
where $N=N(d,p,\nu_1,\nu_2,K_w)$.
It only remains to take a large $\kappa$ and then a small $\gamma_1$ so that
\begin{equation*}
    N\left(\kappa^{-\alpha}+\kappa^{\frac{d+2}{q}}\gamma_1^{\frac{1}{q\nu}}\right)\leq\frac{1}{2}.
\end{equation*}
The lemma is proved.
\end{proof}

\begin{theorem} \label{thm11271115}
There exist constants $\gamma_0>0$, $\Lambda_0\geq1$, and $N>0$, depending only on $d,p,\nu_1,\nu_2$, and $K_w$, such that under Assumption \ref{as_smo}   ($\gamma_0$), for any $\lambda\geq\Lambda_0R_0^{-2}$ and $u\in W_p^2(\bR^d,w)$,
\begin{equation} \label{app:nd-estimate}
    \|D^2u\|_{p,w}+\sqrt{\lambda}\|\nabla u\|_{p,w}+\lambda\|u\|_{p,w}\leq N\|\cL_0u-\lambda u\|_{p,w}.
\end{equation}
\end{theorem}

\begin{proof}
Since $C_c^\infty(\bR^d)$ is dense in $W_p^2(\bR^d,w)$ by Proposition \ref{prop11231952}, we may assume that $u\in C_c^\infty(\bR^d)$.

\emph{Step 1.}
Suppose that Assumption \ref{as_smo} ($\gamma_1$) holds with the constant $\gamma_1$ in Lemma \ref{lem11271045}.
We prove that
\begin{equation} \label{app:nd-global}
    \|D^2u\|_{p,w}\leq N\left(\|\cL_0u\|_{p,w}+R_0^{-1}\|\nabla u\|_{p,w}+R_0^{-2}\|u\|_{p,w}\right),
\end{equation}
where $N=N(d,p,\nu_1,\nu_2,K_w)$.
Take $\zeta\in C_c^\infty(B_1)$ such that $\|\zeta\|_{L_p(\bR^d)}=1$, and for $z\in\bR^d$, let
\begin{equation*}
    \zeta_z(x):=R_0^{-d/p}\zeta\left((x-z)/R_0\right).
\end{equation*}
Then, for any $x\in\bR^d$,
\begin{equation} \label{app:cutoffs}
    \int_{\bR^d}|\zeta_z(x)|^pdz=1,\qquad \int_{\bR^d}|D^k\zeta_z(x)|^pdz=NR_0^{-kp},\quad k=1,2.
\end{equation}
Since $u\zeta_z$ is supported in $B_{R_0}(z)$, by Lemma \ref{lem11271045} and the product rule,
\begin{align*}
    \|\zeta_zD^2u\|_{p,w} &\leq \|D^2(u\zeta_z)\|_{p,w}+N\||\nabla u||\nabla\zeta_z|\|_{p,w}+N\|uD^2\zeta_z\|_{p,w}
    \\
    &\leq N\|\zeta_z\cL_0u\|_{p,w}+N\||\nabla u||\nabla\zeta_z|\|_{p,w}+N\|uD^2\zeta_z\|_{p,w}.
\end{align*}
Taking the $L_p(\bR^d)$-norms of both sides with respect to $z$ and using \eqref{app:cutoffs}, we get \eqref{app:nd-global}.

\emph{Step 2.}
Let $\tilde{A}$ and $\tilde{w}$ be as in Lemma \ref{lem11261331}, and denote $\|h\|_{p,\tilde{w}}:=\|h\|_{L_p(\bR^{d+1},\tilde{w})}$.
By Lemma \ref{lem11261331}, there exists $\gamma_0=\gamma_0(d,p,\nu_1,\nu_2,K_w)>0$ such that under Assumption \ref{as_smo} ($\gamma_0$), Step 1 is applicable to $\tilde{A}$ and $\tilde{w}$ on $\bR^{d+1}$.
That is, for any $\tilde{u}\in C_c^\infty(\bR^{d+1})$,
\begin{equation} \label{eq11261335}
    \|D^2\tilde{u}\|_{p,\tilde{w}}\leq N\left(\|\cL_0\tilde{u}+\tilde{u}_{ss}\|_{p,\tilde{w}}+R_0^{-1}\|\nabla\tilde{u}\|_{p,\tilde{w}}+R_0^{-2}\|\tilde{u}\|_{p,\tilde{w}}\right),
\end{equation}
where $D^2\tilde{u}$ and $\nabla\tilde{u}$ are taken with respect to $(x,s)$.
Let $\lambda>0$, and take a nonzero function $\chi\in C_c^\infty(\bR)$.
For $T\geq1$, denote $\chi_T(s):=\chi(s/T)$, and consider
\begin{equation*}
    \tilde{u}_m(x,s):=u(x)\phi_m(s)\chi_T(s),\quad m=1,2,
\end{equation*}
where $\phi_1(s):=\cos(\sqrt{\lambda}s)$ and $\phi_2(s):=\sin(\sqrt{\lambda}s)$.
Since $\phi_m''=-\lambda\phi_m$,
\begin{equation*}
    \cL_0\tilde{u}_m+(\tilde{u}_m)_{ss}=(\cL_0u-\lambda u)\phi_m\chi_T+u\left(2\phi_m'\chi_T'+\phi_m\chi_T''\right).
\end{equation*}
Note that for any function $h$ on $\bR^d$ and $k=0,1,2$,
\begin{equation*}
    \|h(x)\chi_T^{(k)}(s)\|_{p,\tilde{w}}=T^{1/p-k}\|\chi^{(k)}\|_{L_p(\bR)}\|h\|_{p,w}.
\end{equation*}
Thus, by $|\phi_m|\leq1$ and $|\phi_m'|\leq\sqrt{\lambda}$,
\begin{align*}
    \|\cL_0\tilde{u}_m+(\tilde{u}_m)_{ss}\|_{p,\tilde{w}}&\leq T^{1/p}\|\chi\|_{L_p(\bR)}\|\cL_0u-\lambda u\|_{p,w}+NT^{1/p-1},
    \\
    \|\nabla\tilde{u}_m\|_{p,\tilde{w}}&\leq T^{1/p}\|\chi\|_{L_p(\bR)}\left(\|\nabla u\|_{p,w}+\sqrt{\lambda}\|u\|_{p,w}\right)+NT^{1/p-1},
    \\
    \|\tilde{u}_m\|_{p,\tilde{w}}&\leq T^{1/p}\|\chi\|_{L_p(\bR)}\|u\|_{p,w},
\end{align*}
where $N$ is independent of $T$.
On the other hand, since $|\phi_1|+|\phi_2|\geq1$ and $|\phi_1'|+|\phi_2'|\geq\sqrt{\lambda}$, by considering $D_x^2\tilde{u}_m$, $\nabla_x(\tilde{u}_m)_s$, and $(\tilde{u}_m)_{ss}$, we have
\begin{equation*}
    T^{1/p}\|\chi\|_{L_p(\bR)}\left(\|D^2u\|_{p,w}+\sqrt{\lambda}\|\nabla u\|_{p,w}+\lambda\|u\|_{p,w}\right)\leq3\sum_{m=1}^2\|D^2\tilde{u}_m\|_{p,\tilde{w}}+NT^{1/p-1}.
\end{equation*}
Thus, applying \eqref{eq11261335} to $\tilde{u}_1$ and $\tilde{u}_2$, dividing both sides by $T^{1/p}\|\chi\|_{L_p(\bR)}$, and letting $T\to\infty$, we obtain
\begin{align*}
    &\|D^2u\|_{p,w}+\sqrt{\lambda}\|\nabla u\|_{p,w}+\lambda\|u\|_{p,w}
    \\
    &\leq N\|\cL_0u-\lambda u\|_{p,w}+NR_0^{-1}\left(\|\nabla u\|_{p,w}+\sqrt{\lambda}\|u\|_{p,w}\right)+NR_0^{-2}\|u\|_{p,w},
\end{align*}
where $N=N(d,p,\nu_1,\nu_2,K_w)$.
If $\lambda\geq\Lambda_0R_0^{-2}$ with $\Lambda_0\geq1$, then $R_0^{-1}\leq\Lambda_0^{-1/2}\sqrt{\lambda}$, and the last two terms are bounded by
\begin{equation*}
    N\Lambda_0^{-1/2}\left(\sqrt{\lambda}\|\nabla u\|_{p,w}+\lambda\|u\|_{p,w}\right).
\end{equation*}
Therefore, we get \eqref{app:nd-estimate} by taking $\Lambda_0$ so that $N\Lambda_0^{-1/2}\leq1/2$.
The theorem is proved.
\end{proof}

\subsection{Divergence form equations}

As in the non-divergence case, we start with operators whose coefficients depend only on $x^1$.

\begin{lemma} \label{lem11271127}
Let $q\in(1,\infty)$ and $\lambda>0$, and let $\bar{A}=(\bar{a}^{ij})_{i,j=1}^d:\bR\to\bR^{d\times d}$ be a measurable function satisfying \eqref{eq_ellip}.
Let $\kappa\geq4$, $r>0$, $x_0\in\bR^d$, and $g_0,g_1,\dots,g_d\in L_q(B_{\kappa r}(x_0))$.
Suppose that $v\in W_q^1(B_{\kappa r}(x_0))$ satisfies
\begin{equation} \label{eq11261340}
    D_{x^i}\left(\bar{a}^{ij}(x^1)v_{x^j}\right)-\lambda v=D_{x^i}g_i+g_0 \quad \text{ in } B_{\kappa r}(x_0).
\end{equation}
Then
\begin{align} \label{eq11271128}
    \aint_{B_r(x_0)}\left|Z-(Z)_{B_r(x_0)}\right|dx &\leq N \kappa^{-(1-1/q)}\left(\aint_{B_{\kappa r}(x_0)}\left(|\nabla v|+\sqrt{\lambda}|v|\right)^q dx\right)^{1/q} \nonumber
    \\
    &\quad+N\kappa^{d/q}\left(\aint_{B_{\kappa r}(x_0)}\left(|g|+\lambda^{-1/2}|g_0|\right)^q dx\right)^{1/q},
\end{align}
where $g:=(g_1,\dots,g_d)$,
\begin{equation*}
    Z=Z[v]:=\left(\sqrt{\lambda}v,v_{x^2},\dots,v_{x^d},\bar{a}^{1j}(x^1)v_{x^j}\right),
\end{equation*}
and $N=N(d,q,\nu_1,\nu_2)$.
\end{lemma}

\begin{proof}
We use two known results for the operator in \eqref{eq11261340}.
First, for any $G_0,G_1,\dots,G_d\in L_q(\bR^d)$, there exists a unique solution $b\in W_q^1(\bR^d)$ to
\begin{equation} \label{eq11271138}
    D_{x^i}\left(\bar{a}^{ij}(x^1)b_{x^j}\right)-\lambda b=D_{x^i}G_i+G_0 \quad\text{ in }\bR^d,
\end{equation}
and
\begin{equation} \label{eq11271129}
    \|\nabla b\|_{L_q(\bR^d)}+\sqrt{\lambda}\|b\|_{L_q(\bR^d)}\leq N\left(\sum_{i=1}^d\|G_i\|_{L_q(\bR^d)}+\lambda^{-1/2}\|G_0\|_{L_q(\bR^d)}\right).
\end{equation}
Indeed, \eqref{eq11271129} follows by applying the parabolic estimate in \cite[Theorem 2.2 $(i)$, $(iii)$]{DK11high} to $\eta(t/T)b(x)$ with a nonzero $\eta\in C_c^\infty(\bR)$ and letting $T\to\infty$, and the solvability follows from \eqref{eq11271129} and the method of continuity.

Second, if $h\in W_q^1(B_R(x_0))$ satisfies \eqref{eq11261340} in $B_R(x_0)$ with $g_0=g_1=\dots=g_d=0$, then
\begin{equation} \label{app:div-holder}
    [Z[h]]_{C^{0,1-1/q}(B_{R/2}(x_0))}\leq NR^{-(1-1/q)}\left(\aint_{B_R(x_0)}\left(|\nabla h|+\sqrt{\lambda}|h|\right)^qdx\right)^{1/q}.
\end{equation}
When $\bar{A}$ and $h$ are smooth, this follows from \cite[Lemma 7.4 $(i)$]{DK18} and scaling.
The general case follows from an approximation argument, where one mollifies $\bar{A}$ and uses \eqref{eq11271129} (cf. \cite[Remark 5.8]{DK18}).

Now let $b\in W_q^1(\bR^d)$ be the solution to \eqref{eq11271138} with $G_i=g_i1_{B_{\kappa r}(x_0)}$, $i=0,1,\dots,d$, and let $h:=v-b$.
Then $h$ satisfies \eqref{eq11261340} in $B_{\kappa r}(x_0)$ with $g_0=g_1=\dots=g_d=0$.
Since $\kappa\geq4$, by \eqref{app:div-holder} with $R=\kappa r$ and \eqref{eq11271129},
\begin{align*}
    \aint_{B_r(x_0)}\left|Z[h]-(Z[h])_{B_r(x_0)}\right|dx &\leq N\kappa^{-(1-1/q)}\left(\aint_{B_{\kappa r}(x_0)}\left(|\nabla h|+\sqrt{\lambda}|h|\right)^qdx\right)^{1/q}
    \\
    &\leq N\kappa^{-(1-1/q)}\left(\aint_{B_{\kappa r}(x_0)}\left(|\nabla v|+\sqrt{\lambda}|v|\right)^qdx\right)^{1/q}
    \\
    &\quad+N\left(\aint_{B_{\kappa r}(x_0)}\left(|g|+\lambda^{-1/2}|g_0|\right)^qdx\right)^{1/q}.
\end{align*}
Moreover, since $|Z[b]|\leq N(|\nabla b|+\sqrt{\lambda}|b|)$, again by \eqref{eq11271129},
\begin{align*}
    \aint_{B_r(x_0)}\left|Z[b]-(Z[b])_{B_r(x_0)}\right|dx &\leq N\left(\aint_{B_r(x_0)}\left(|\nabla b|+\sqrt{\lambda}|b|\right)^qdx\right)^{1/q}
    \\
    &\leq N\kappa^{d/q}\left(\aint_{B_{\kappa r}(x_0)}\left(|g|+\lambda^{-1/2}|g_0|\right)^qdx\right)^{1/q}.
\end{align*}
Since $Z[v]=Z[h]+Z[b]$, combining these estimates yields \eqref{eq11271128}.
The lemma is proved.
\end{proof}

\begin{lemma} \label{lem11271136}
There exist constants $\gamma_2>0$ and $N>0$, depending only on $d,p,\nu_1,\nu_2$, and $K_w$, such that under Assumption \ref{as_smo} ($\gamma_2$), the following holds.
Let $\lambda>0$, $x_0\in\bR^d$, and $f_0,f_1,\dots,f_d\in L_p(\bR^d,w)$, and let $u\in W_p^1(\bR^d,w)$ be a weak solution to
\begin{equation} \label{eq11271137}
    \cL_0^{\text{div}}u-\lambda u=D_{x^i}f_i+f_0 \quad\text{in }\bR^d
\end{equation}
such that $u=0$ outside $B_{R_0}(x_0)$.
Then
\begin{equation} \label{eq11271139}
    \|\nabla u\|_{p,w}+\sqrt{\lambda}\|u\|_{p,w}\leq N\left(\|f\|_{p,w}+\lambda^{-1/2}\|f_0\|_{p,w}\right),
\end{equation}
where $f:=(f_1,\dots,f_d)$.
\end{lemma}

\begin{proof}
Denote
\begin{equation*}
    U:=|\nabla u|+\sqrt{\lambda}|u|,\qquad F:=|f|+\lambda^{-1/2}|f_0|.
\end{equation*}
Let $q$, $\mu$, $\nu$, $\bM_q$, and $\bM_{q\mu}$ be as in the proof of Lemma \ref{lem11271045}.
Since $w\in A_{p/(q\mu)}(\bR^d)$, by H\"older's inequality, we have $L_p(\bR^d,w)\subset L_{q\mu,\text{loc}}(\bR^d)$, and thus $U,F\in L_{q\mu,\text{loc}}(\bR^d)$.
Let $\kappa\geq4$ and $\gamma_2>0$ be constants to be chosen later.
For an open dyadic cube $Q$, let $B_r(x_Q)$, $\hat{x}$, $\rho$, $\cR$, $\bar{A}$, and $\tilde{A}$ be as in the proof of Lemma \ref{lem11271045} with $\gamma_2$ in place of $\gamma_1$, and let $x$ and $y$ be related by $y=\cR(x-\hat{x})$.
Then $\bar{A}$ satisfies \eqref{eq_ellip}, and \eqref{app:error} holds with $\gamma_2$ in place of $\gamma_1$.

Let $v(y):=u(\hat{x}+\cR^{-1}y)$.
By \eqref{eq11261332}, $v$ satisfies
\begin{equation*}
    D_{y^i}\left(\bar{a}^{ij}(y^1)v_{y^j}\right)-\lambda v=D_{y^i}\left(\tilde{f}_i+(\bar{a}^{ij}(y^1)-\tilde{a}^{ij})v_{y^j}\right)+\tilde{f}_0 \quad\text{in }\bR^d,
\end{equation*}
where $(\tilde{f}_1,\dots,\tilde{f}_d)(y):=\cR f(x)$ and $\tilde{f}_0(y):=f_0(x)$.
Note that
\begin{equation*}
    \left|(\bar{A}(y^1)-\tilde{A}(y))\nabla v(y)\right|\leq\left|A(x)-\bar{A}_{\hat{x},\rho}(y^1)\right||\nabla u(x)|.
\end{equation*}
Since $\nabla u=0$ a.e.\ outside $B_{R_0}(x_0)$, as in \eqref{app:nd-perturbation},
\begin{equation*}
    \left(\aint_{B_{\kappa r}(x_Q)}\left|(\bar{A}(y^1)-\tilde{A}(y))\nabla v(y)\right|^qdx\right)^{1/q}\leq N\gamma_2^{\frac{1}{q\nu}}\left(\aint_{B_{\kappa r}(x_Q)}U^{q\mu}dx\right)^{\frac{1}{q\mu}}.
\end{equation*}
Denote
\begin{equation*}
    Z_Q(x):=\left(\sqrt{\lambda}v,v_{y^2},\dots,v_{y^d},\bar{a}^{1j}(y^1)v_{y^j}\right)(y).
\end{equation*}
Then, by Lemma \ref{lem11271127} applied to $v$ and $\bar{A}$,
\begin{align} \label{eq11261341}
    &\aint_{B_r(x_Q)}\left|Z_Q-(Z_Q)_{B_r(x_Q)}\right|dx \nonumber
    \\
    &\leq N\kappa^{-(1-1/q)}\left(\aint_{B_{\kappa r}(x_Q)}U^qdx\right)^{1/q}+N\kappa^{d/q}\left(\aint_{B_{\kappa r}(x_Q)}F^qdx\right)^{1/q} \nonumber
    \\
    &\quad+N\kappa^{d/q}\gamma_2^{\frac{1}{q\nu}}\left(\aint_{B_{\kappa r}(x_Q)}U^{q\mu}dx\right)^{\frac{1}{q\mu}}.
\end{align}

Now we define $U_Q:=|Z_Q|$ on $Q$.
Since $\bar{a}^{11}\geq\nu_1$, we have $|v_{y^1}|\leq N|Z_Q|$, and thus $N^{-1}U\leq U_Q\leq NU$ a.e.\ on $Q$, where $N=N(d,\nu_1,\nu_2)$.
Moreover, since $Q\subset B_r(x_Q)$ and $|B_r(x_Q)|=N(d)|Q|$,
\begin{equation*}
    \aint_Q|U_Q-(U_Q)_Q|dx\leq N\aint_{B_r(x_Q)}\left|Z_Q-(Z_Q)_{B_r(x_Q)}\right|dx.
\end{equation*}
Therefore, by \eqref{eq11261341}, for any $z\in Q$,
\begin{equation*}
    \aint_Q|U_Q-(U_Q)_Q|dx\leq G(z),
\end{equation*}
where
\begin{equation*}
    G:=N\kappa^{d/q}\bM_qF+N\kappa^{-(1-1/q)}\bM_qU+N\kappa^{d/q}\gamma_2^{\frac{1}{q\nu}}\bM_{q\mu}U.
\end{equation*}
Thus, by Lemma \ref{lem11271109} and the weighted maximal function theorem,
\begin{equation*}
    \|U\|_{p,w}\leq N\kappa^{d/q}\|F\|_{p,w}+N\left(\kappa^{-(1-1/q)}+\kappa^{d/q}\gamma_2^{\frac{1}{q\nu}}\right)\|U\|_{p,w},
\end{equation*}
where $N=N(d,p,\nu_1,\nu_2,K_w)$.
As in the proof of Lemma \ref{lem11271045}, we get \eqref{eq11271139} by taking a large $\kappa$ and then a small $\gamma_2$.
The lemma is proved.
\end{proof}

\begin{theorem} \label{thm11271141}
There exist constants $\gamma_0>0$, $\Lambda_0\geq1$, and $N>0$, depending only on $d,p,\nu_1,\nu_2$, and $K_w$, such that under Assumption \ref{as_smo} ($\gamma_0$), the following holds.
Let $\lambda\geq\Lambda_0R_0^{-2}$ and $f_0,f_1,\dots,f_d\in L_p(\bR^d,w)$, and let $u\in W_p^1(\bR^d,w)$ be a weak solution to \eqref{eq11271137}.
Then
\begin{equation} \label{app:div-resolvent-estimate}
    \|\nabla u\|_{p,w}+\sqrt{\lambda}\|u\|_{p,w}\leq N\left(\|f\|_{p,w}+\lambda^{-1/2}\|f_0\|_{p,w}\right).
\end{equation}
\end{theorem}

\begin{proof}
Let $\gamma_0:=\gamma_2$, where $\gamma_2$ is the constant introduced in Lemma \ref{lem11271136}, and let $\zeta_z$ be the functions in the proof of Theorem \ref{thm11271115}.
Then $u\zeta_z\in W_p^1(\bR^d,w)$ vanishes outside $B_{R_0}(z)$, and it is a weak solution to
\begin{align*}
    \cL_0^{\text{div}}(u\zeta_z)-\lambda u\zeta_z = D_{x^i}\left(\zeta_zf_i+a^{ij}u(\zeta_z)_{x^j}\right) +\zeta_zf_0-f_i(\zeta_z)_{x^i}+a^{ij}u_{x^j}(\zeta_z)_{x^i}.
\end{align*}
Thus, by Lemma \ref{lem11271136},
\begin{align*}
    &\|\zeta_z\nabla u\|_{p,w}+\sqrt{\lambda}\|\zeta_zu\|_{p,w}
    \\
    &\leq N\left(\|\zeta_zf\|_{p,w}+\lambda^{-1/2}\|\zeta_zf_0\|_{p,w}\right)+N\|u\nabla\zeta_z\|_{p,w}+N\lambda^{-1/2}\|(|f|+|\nabla u|)|\nabla\zeta_z|\|_{p,w}.
\end{align*}
Taking the $L_p(\bR^d)$-norms of both sides with respect to $z$ and using \eqref{app:cutoffs}, we get
\begin{align*}
    \|\nabla u\|_{p,w}+\sqrt{\lambda}\|u\|_{p,w} &\leq N\left(\|f\|_{p,w}+\lambda^{-1/2}\|f_0\|_{p,w}\right)
    \\
    &\quad+NR_0^{-1}\|u\|_{p,w}+N\lambda^{-1/2}R_0^{-1}\left(\|f\|_{p,w}+\|\nabla u\|_{p,w}\right).
\end{align*}
If $\lambda\geq\Lambda_0R_0^{-2}$ with $\Lambda_0\geq1$, then $\lambda^{-1/2}R_0^{-1}\leq\Lambda_0^{-1/2}$, and the last two terms are bounded by
\begin{equation*}
    N\|f\|_{p,w}+N\Lambda_0^{-1/2}\left(\|\nabla u\|_{p,w}+\sqrt{\lambda}\|u\|_{p,w}\right).
\end{equation*}
Therefore, we get \eqref{app:div-resolvent-estimate} by taking $\Lambda_0$ so that $N\Lambda_0^{-1/2}\leq1/2$.
The theorem is proved.
\end{proof}

\subsection{Proof of Proposition \ref{prop11262233}}

\begin{proof}[Proof of Proposition \ref{prop11262233}]
Let $\gamma_0$, $\Lambda_0$, and $N$ be constants such that both Theorems \ref{thm11271115} and \ref{thm11271141} hold, and denote $\delta:=\gamma_0$, $\Lambda:=\Lambda_0$, and $N_0:=N$.
Suppose that Assumption \ref{as_smo} ($\delta$) holds for some $R_0>0$, and let $\lambda\geq\tilde{\lambda}_0$.
Then \eqref{eq11262230} and \eqref{eq11262231} follow from \eqref{app:nd-estimate} and \eqref{app:div-resolvent-estimate}, respectively.
These estimates also yield the uniqueness of solutions.
Lastly, since the existence of solutions is known when $\cL_0=\cL_0^{\text{div}}=\Delta$ (see \cite[Section 8]{DK18}), the general case follows from the above estimates and the method of continuity.
The proof is completed.
\end{proof}

\section*{Acknowledgement} \pdfbookmark{Acknowledgement}{Acknowledgement}

The main idea of this manuscript is that of the authors. AI was then used to refine the arguments and simplify the proofs. The final version of this manuscript was rewritten by the authors, with AI assistance to correct typos and mistakes.




\end{document}